\documentclass[a4paper]{article}

\usepackage[english]{babel}
\usepackage[T1]{fontenc}
\usepackage{amssymb}
\usepackage{amsthm}
\usepackage{makeidx}
\usepackage{color}
\usepackage{fullpage}
\usepackage{tikz}
\usepackage{mathtools}
\usepackage{multirow}
\usepackage[all]{xy}
\usepackage{comment}
\usepackage{authblk}
\usepackage[backend=biber,style=numeric,natbib=true]{biblatex}

\usepackage[shortlabels]{enumitem}
\usepackage{csquotes}

\makeatletter
\g@addto@macro\bfseries{\boldmath}
\makeatother

\usepackage[a4paper,top=3cm,bottom=2cm,left=2cm,right=2cm,marginparwidth=1.75cm]{geometry}

\usepackage{amsmath}
\usepackage{graphicx}
\usepackage[colorlinks=true, allcolors=blue]{hyperref}
\usepackage[all]{xy}

\def \N {{\mathbb N}}

\def \Z {{\mathbb Z}}
\def \Q {{\mathbb Q}}
\def \R {{\mathbb R}}
\def \O {{\mathcal O}}

\newtheorem{defi}{Definition}[section]
\newtheorem{example}[defi]{Example}
\newtheorem{thm}[defi]{Theorem}
\newtheorem{coro}[defi]{Corollary}
\newtheorem{lem}[defi]{Lemma}

\newtheorem{pro}[defi]{Proposition}
\newtheorem{rmk}[defi]{Remark}

\title{Indecomposables of simplest cubic fields with a defining root of prime index higher than $3$}
\author[1]{Daniel Gil-Muñoz}
\author[2]{Magdaléna Tinková}
\affil[1]{Departament de Matem\`atiques, Universitat Polit\`ecnica de Catalunya, Campus Diagonal Besòs, Edifici A (EEBE), Av. Eduard Maristany 16, 08019 Barcelona, Spain\bigskip}
\affil[2]{Faculty of Information Technology, Czech Technical University in Prague, Th\'akurova 9, 160 00 Praha 6, Czech Republic}

\date{}

\makeatletter
\renewcommand\paragraph{\@startsection{paragraph}{4}{\z@}%
	{-2.5ex\@plus -1ex \@minus -.25ex}%
	{1.25ex \@plus .25ex}%
	{\normalfont\normalsize\bfseries}}
\makeatother
\begin{document}
\maketitle

\begin{abstract}
We study the indecomposables of non-monogenic simplest cubic fields $K=\Q(\rho)$ for which $[\O_K:\Z[\rho]]=p$ is a prime greater than $3$. We prove that such fields exist precisely when $p\equiv1\,(\mathrm{mod}\,3)$. Using the description of indecomposables in terms of two parallelepipeds in the Minkowski space, we obtain a complete characterization of the indecomposables in the first parallelepiped, showing that they are precisely the integers of minimal trace one and providing explicit arithmetic criteria for their determination. Their number $I(p)$ depends only on $p$ and satisfies $I(p)=\frac{p}{8}+O(\sqrt{p})$. Furthermore, we characterize which indecomposabels of the $\Z$-order $\Z[\rho]$ remain indecomposable in $\O_K$ and identify an additional family of indecomposables in the second parallelepiped.
\end{abstract}

\section{Introduction}

In recent years, research in number theory has started to bring to light the usefulness of the so-called indecomposable integers in the study of universal quadratic forms. This is an old topic already picked up by Lagrange, who proved that every positive integer can be written as the sum of four squares, which can be translated to the fact that the quadratic form $x^2+y^2+z^2+w^2$ is universal over $\Z$. In that case, we study the ring of integers $\Z$ of the field $\Q$, but to generalize this problem, we can consider the ring of algebraic integers of any totally real number field $K$. In this setting, a totally positive definite integral quadratic form is called universal if it represents every totally positive integer in $K$.

In this direction, we can mention that, for example, the quadratic form $x^2+y^2+z^2$ is universal over the ring of integers of $K=\Q(\sqrt{5})$. However, in general, the shape of these forms is more complicated, and one way to construct them is to choose the elements lying on the diagonal carefully. At this point, the indecomposable integers appear as a possible tool. 

By a result of Hsia, Kitaoka, and Kneser \cite{hkk78}, we know that every totally real number field admits such a form, and the question is about the minimal number of its variables (which is, e.g., $4$ for $\Z$). Using a construction including indecomposable integers, Blomer and Kala \cite{blomerkala2015} proved that for every $n$, there are infinitely many real quadratic fields admitting no classical universal quadratic form in $n$ variables, showing that this minimal number of variables can exceed any bound, even independently of the degree of the fields.

Although this result stimulated considerably the study of indecomposables, relatively little is known about their explicit structure beyond small degrees (concretely, for degrees $2$, $3$, and $4$). In real quadratic fields, the indecomposable integers are linked with classical continued fractions \cite{dressscharlau}, giving their full characterization. Although there were some attempts to find a similar relation of these elements in higher-degree fields and (multidimensional) continued fractions \cite{kalasgallovatinkova}, currently, it has not reached the quality of the connection in quadratic fields. 

On the other hand, for some cases of totally real fields $K$, it was possible to reach a full characterization of indecomposables due to a method by Kala and the second author \cite[Section 4, p. 11-12]{kalatinkova}. In the cubic case, when a proper pair of totally positive units is available, they proved that the indecomposables of $K$ lie, up to multiplication by totally positive units, in the union of two parallelepipeds in the Minkowski space of $K$. Here, by a parallelepiped we mean the set $\mathcal{D}(e_1,e_2,e_3)$ of linear combinations of three edges $e_1,e_2,e_3\in K$ with scalar multiples in $[0,1]$.

Kala and the second author applied the already mentioned method to the so-called simplest cubic fields, an infinite family of cubic fields introduced by Shanks \cite{shanks1974}. More concretely, they obtained a complete characterization in the case $\O_K=\Z[\rho]$, where $\rho$ is the distinguished root of the defining polynomial. These are almost all the cases when $K$ is monogenic, i.e, $\O_K=\Z[\gamma]$ for some $\gamma\in\O_K$. The condition of monogenity was a kind of limitation for a while (see, e.g., \cite{tinkova}), which, with some effort, was partly overcome. That is the case of real biquadratic fields studied by Kala and Man \cite{kalaman}, and also non-monogenic simplest cubic fields, which are the main topic of this paper.

The simplest cubic fields $K=\Q(\rho)$ are generated by the largest root of the polynomial $x^3-ax^2-(a+3)x-1$ with $a\in\Z$, $a\geq -1$. For this family of fields, the two parallelepipeds above are $$\mathcal{D}_1=\mathcal{D}(1,\rho^2,(\rho'')^{-2}),\quad\mathcal{D}_2=\mathcal{D}(1,\rho^2,(\rho')^{-2}),$$ which will be called the first and the second parallelepiped respectively. Whenever $\Delta\coloneqq a^2+3a+9$, the square root of the discriminant of the above polynomial, is square-free, we have $\O_K=\Z[\rho]$, i.e., this gives some cases when $K$ is monogenic, but not all of them (see Section \ref{sec:simpcubfields}). 

In general, an integral basis of a simplest cubic field $K=\Q(\rho)$ is of the form
\[
\left\{1,\frac{j+\rho}{n_1},\frac{k+l\rho+\rho^2}{n_2}\right\}
\]
where $j,k,l,n_1$ and $n_2$ satisfy some additional conditions (see \cite{giltinkova2024}). In \cite{giltinkova2025}, the authors studied the case when this integral basis reduces to
\[
\left\{1,\rho,\frac{k+l\rho+\rho^2}{3}\right\},
\]
and, for these fields, they were able to determine all indecomposable integers. In this paper, we focus on the more general situation where an integral basis of $K$ is
\[
B_p(k,l)\coloneqq\left\{1,\rho,\frac{k+l\rho+\rho^2}{p}\right\},    
\]
with $p$ being a prime and $1\leq k,l\leq p-1$. This condition is equivalent to $\mathrm{ind}(\rho)=p$, where $\mathrm{ind}(\rho)$ is the module index $[\mathcal{O}_K:\mathbb{Z}[\rho]]$. In Proposition \ref{pro:1mod3}, we show that these simplest cubic fields exist if and only if $p \equiv 1\pmod{3}$.

Let $K=\Q(\rho)$ be a simplest cubic field with $\mathrm{ind}(\rho)=p$ and $p\equiv1\,(\mathrm{mod}\,3)$. Suppose in addition that $K$ is determined by a single value of $a$. These conditions together characterize non-monogenity of $K$ (see Theorem \ref{thm:charactmonog} and the following paragraph). We consider the problem of determining the indecomposables of $K$. Write $\mathcal{D}_1^*$ for the open part of $\mathcal{D}_1$, that is, linear combinations are taken in $(0,1)$ instead of $[0,1]$. It is easily seen that all the indecomposables of $K$ at $\mathcal{D}_1$ (other than the three edges) actually lie in $\mathcal{D}_1^*$.

Before stating our first main result, we introduce some notation. For a real number $x\in\mathbb{R}$, we write $\widehat{x}$ for its fractional part, so that $x=\lfloor x\rfloor+\widehat{x}$. For any residue $0\leq c\leq p-1$ modulo $p$, the odd lift of $c$ modulo $2p$ is defined as $c^{\circ}=c+\varepsilon p$, where $\varepsilon=0$ if $c$ is odd and $\varepsilon=1$ otherwise. We keep this meaning for $\varepsilon$ in the sequel. Also, if $m$ is a positive integer and $d\in\mathbb{Z}$, we write $[d]_m$ for the least non-negative residue of $d$ mod $m$. We have succeeded in characterizing all the indecomposables at $\mathcal{D}_1$, as follows.

\begin{thm}\label{thm:indec1stparall} Let $K=\mathbb{Q}(\rho)$ be a non-monogenic simplest cubic field with $\mathrm{ind}(\rho)=p$. Then $$\mathcal{D}_1^*\cap\mathcal{O}_K=\Big\{\alpha(n)=\frac{m+n\rho+o\rho^2}{p}\,\mid1\leq n\leq 2p-1,\,\frac{n}{2}\leq m,o\leq\frac{n}{2}+p,\,m\equiv ko\,(\mathrm{mod}\,p),\,n\equiv lo\,(\mathrm{mod}\,p)\Big\}.$$ Moreover, for each $1\leq n\leq2p-1$, the following statements are equivalent:
\begin{enumerate}
    \item $\alpha(n)$ is indecomposable.
    \item $\mathrm{min}_{\delta\in\mathcal{O}_K^{\vee,+}}\mathrm{Tr}(\delta\alpha(n))=1$.
    \item $n\leq p-4$ and $n$, $[kn]_p$ and $[k^2n]_p$ are odd.
    \item $\Big\lfloor\frac{k^{\circ}n}{2p}\Big\rfloor+\Big\lfloor\frac{\overline{k}^{\circ}n}{2p}\Big\rfloor=\frac{(1+2\varepsilon)n-1}{2}$.
    \item $\widehat{\frac{k^{\circ}n}{2p}}+\widehat{\frac{\overline{k}^{\circ}n}{2p}}=\frac{p-n}{2p}$.
\end{enumerate}
\end{thm}

It is shown that the number of indecomposables at $\mathcal{D}_1^*$ depends only on $p$; let us denote it by $I(p)$. The map $T\colon K\longrightarrow K$ defined by $T(\alpha)=\alpha''(\rho'')^{-2}$ partitions these elements in orbits of size $3$, so  $I(p)\equiv0\,(\mathrm{mod}\,3)$. Our second main result consists in a description for the asymptotic behavior of $I(p)$ as $p$ tends to infinity through primes congruent to $1$ modulo $3$.

\begin{thm}\label{thm:asymptotic1stparall} Let $K=\mathbb{Q}(\rho)$ be a non-monogenic simplest cubic field with $\mathrm{ind}(\rho)=p$. Then $$I(p)=\frac{p}{8}+O(\sqrt{p}).$$
\end{thm}

As for the second parallelepiped, due to the complexity of the structure of their indecomposables, we have restricted to a weaker problem. Namely, we have determined which indecomposable integers of $\mathbb{Z}[\rho]$ are also indecomposables of $K$. Note that the indecomposables of $\mathbb{Z}[\rho]$ are obtained directly from the description of indecomposables when $\mathcal{O}_K=\Z[\rho]$, which was already done by Kala and the second author. In addition, the only one at the first parallelepiped is $1+\rho+\rho^2$, which is decomposable in $K$. Thus, we can consider only the second parallelepiped, where the indecomposables of $\mathbb{Z}[\rho]$ are the elements of the set $$\blacktriangle=\{-v-w\rho+(v+1)\rho^2\,|\,0\leq v\leq a,\,v(a+2)+1\leq w\leq (v+1)(a+1)\}.$$ Our main result in this part is the following:

\begin{thm}\label{thm:indectriangle} Let $K=\mathbb{Q}(\rho)$ be a non-monogenic simplest cubic field with $\mathrm{ind}(\rho)=p$ and integral basis $B_p(k,l)$. Let $L=\frac{a+3+3k}{p}-2$. The indecomposables of $K$ in $\blacktriangle$ are the following:
\begin{enumerate}
    \item $-w\rho+\rho^2$, where $1\leq w\leq L$.
    \item $-v-(v(a+2)+1)\rho+(v+1)\rho^2$, where $a-L+1\leq v\leq a$.
    \item $-v-(v+1)(a+1)\rho+(v+1)\rho^2$, where $0\leq v\leq L-1$.
\end{enumerate}
\end{thm}

Thus, we obtain three lines of $L$ indecomposables each at $\blacktriangle$. This fact illustrates the extent of the loss of indecomposability when passing from $\Z[\rho]$ to $\O_K$. Even though we assume that $p\equiv1\,(\mathrm{mod}\,3)$, Theorem \ref{thm:indectriangle} also holds for $p=3$, in which case $k=1$. Indeed, if we specialize the conclusions of Theorem \ref{thm:indectriangle} to that case, we recover the list of indecomposables in $\blacktriangle$ given by the authors in \cite[Theorem 1.1 (ii), (iii) and (iv)]{giltinkova2025}.

This paper is organized as follows. In Section \ref{sec:scfprimeindex} we establish the necessary setting with simplest cubic fields $K=\mathbb{Q}(\rho)$ with $\mathrm{ind}(\rho)=p$. We provide some relations between the parameters $k$ and $l$ from an integral basis $B_p(k,l)$ and we prove the characterization of its existence with the condition that $p\equiv1\,(\mathrm{mod}\,3)$. We shall study the first parallelepiped $\mathcal{D}_1$ at Section \ref{sec:firstparall}, where we prove Theorems \ref{thm:indec1stparall} and \ref{thm:asymptotic1stparall}. Finally, Section \ref{sec:indectriangle} is devoted to the proof of Theorem \ref{thm:indectriangle}. Moreover, we also identify another family of indecomposables outside $\Z[\rho]$ in Section \ref{subsect:new_inde_second}.

\section*{Declaration of AI use}

During the preparation of this manuscript, the authors used ChatGPT (OpenAI, GPT-6 model) as an auxiliary tool for mathematical research, proof development, literature exploration, and manuscript revision.

The original arithmetic results on simplest cubic fields of prime index (Section \ref{sec:scfprimeindex}), the initial investigations of indecomposables in the first parallelepiped (Section \ref{sec:firstparall}), and the geometric observation that the indecomposables inherited from $\mathbb Z[\rho]$ are confined to three boundary portions of a triangle (Section \ref{sec:indectriangle}) were obtained independently by the authors.

AI provided substantive assistance in completing the characterization of indecomposables in the first parallelepiped at Theorem \ref{thm:indec1stparall}, developing the geometric argument for their asymptotic count at Theorem \ref{thm:asymptotic1stparall}, and deriving the sharp bounds and completing the classification of indecomposables in the triangle at Theorem \ref{thm:indectriangle}. It also assisted in refining certain proofs, including Proposition \ref{pro:1mod3}.

The AI-generated mathematical suggestions were critically examined, corrected where necessary, and incorporated into the manuscript under the authors' supervision. The authors take full responsibility for the correctness and originality of the final results.

\section{Preliminaries}

\subsection{Integral bases and monogenity of a number field}

Let $K$ be a degree $n$ number field and write $\mathcal{O}_K$ for its ring of integers. The structure of $\mathbb{Q}$-vector space for $K$ restricts to a structure of $\mathbb{Z}$-module for $\mathcal{O}_K$, and since $\mathbb{Z}$ is a PID, $\mathcal{O}_K$ is $\mathbb{Z}$-free with rank $n$. An integral basis of $K$ is a free basis of this module structure.

Let $\sigma_1,\dots,\sigma_n$ be the embeddings of $K$ in an algebraic closure. The discriminant of an $n$-tuple $(\alpha_i)_{i=1}^n$ is defined as $$\mathrm{disc}((\alpha_i)_{i=1}^n)=\mathrm{det}((\sigma_i(\alpha_j))_{i,j=1}^n)^2.$$ It is an invariant of the integral bases of $K$. Therefore, we can define the discriminant of $K$, denoted $\mathrm{disc}(K)$, as the discriminant of any of its integral bases. The conductor of $K$ is the smallest positive integer number $\mathfrak{c}$ such that $K$ is a subfield of the $\mathfrak{c}$-th cyclotomic field. If $K$ is cyclic, it is known that $\mathfrak{c}^2=\mathrm{disc}(K)$, which is the so-called conductor-discriminant formula.

We say that $K$ is monogenic if there is some $\gamma\in\mathcal{O}_K$ such that $\mathcal{O}_K=\mathbb{Z}[\gamma]$. A quadratic field $K=\mathbb{Q}(\sqrt{m})$ is always monogenic. However, the study of the monogenity for higher degree number fields is a very tricky question. 

Given $\rho\in\mathcal{O}_K$ with $K=\mathbb{Q}(\rho)$, the module index of $\rho$, denoted by $\mathrm{ind}(\rho)$, is defined as $$\mathrm{ind}(\rho)=[(\mathcal{O}_K,+):(\mathbb{Z}[\rho],+)].$$ It is a standard result that \begin{equation}\label{eq:discind}
    \mathrm{disc}(\rho)=\mathrm{ind}(\rho)^2\mathrm{disc}(K),
\end{equation}
where $\mathrm{disc}(\rho)\coloneqq\mathrm{disc}(1,\rho,\dots,\rho^{n-1})$. Of course, $\mathrm{ind}(\rho)=1$ if and only if $\mathcal{O}_K=\mathbb{Z}[\rho]$.

It is known that any cubic field admits an integral basis of the form \begin{equation}\label{eq:genformintbasis}
    B_{n_1,n_2}^{j,k,l}=\Big\{1,\frac{j+\rho}{n_1},\frac{k+l\rho+\rho^2}{n_2}\Big\},
\end{equation} where $j,k,l\in\mathbb{Z}$ and $n_1,n_2\in\mathbb{Z}_{>0}$ are such that $n_1\mid n_2$ (see for example \cite[Theorem 13]{marcus}). Moreover, from the definition of module index it follows that $\mathrm{ind}(\rho)=n_1n_2$.

\subsection{Indecomposables in totally real number fields}

Now, assume that $K$ is a totally real number field. An element of $K$ is said to be totally positive if its image after applying each embedding of $K$ in $\mathbb{R}$ is positive. We can then define a partial order relation $\succ$ in $K$ as follows: for elements $\alpha,\beta\in K$, we say that $\alpha\succ\beta$ if $\alpha-\beta$ is totally positive.

The set of totally positive elements in $\mathcal{O}_K$ is denoted by $\mathcal{O}_K^+$. Likewise, if $\mathcal{O}$ is a $\mathbb{Z}$-order of $K$, we write $\mathcal{O}^+$ for its subset of totally positive elements. An \textbf{indecomposable} of a $\mathbb{Z}$-order $\mathcal{O}$ of $K$ is an element $\alpha\in\mathcal{O}^+$ such that $\alpha\neq\beta+\gamma$ for every $\beta,\gamma\in\mathcal{O}^+$. An indecomposable of $\mathcal{O}_K$ will be also called an indecomposable of $K$. We will deal exclusively with indecomposables of $K$ in the sequel, even though most of our claims also hold for indecomposables of any $\mathbb{Z}$-order.

We write $\mathrm{Tr}$ and $N$ for the trace and norm maps of $K$. The codifferent of $\mathcal{O}_K$ is defined as $$\mathcal{O}_K^{\vee}=\{\delta\in K\,|\,\text{Tr}(\delta\alpha)\in\mathbb{Z}\hbox{ for every }\alpha\in\mathcal{O}_K\},$$ and its subset of totally positive elements will be denoted by $\mathcal{O}_K^{\vee,+}$. The minimal trace of an element $\alpha\in\mathcal{O}_K^+$ is the integer number $$\mathrm{min}_{\delta\in\mathcal{O}_K^{\vee,+}}\mathrm{Tr}(\delta\alpha).$$ It is trivial that the elements with minimal trace $1$ are indecomposable.

Every element $\alpha\in\mathcal{O}_K^+$ is a sum of indecomposables of $K$. This can be easily proved, for instance, by induction on its trace. Therefore, the knowledge of a full list of indecomposables of $K$ provides an important piece of information on the additive structure of $\mathcal{O}_K$. We review the method by Kala and the second author \cite{kalatinkova} so as to determine the indecomposables of $K$.
Following \cite[p. 2]{thomasvasquez}, we consider the notion of proper pair of totally positive units.

\begin{defi} Let $K$ be a totally real cubic field. A pair $(\alpha,\beta)$ of totally positive units of $K$ is said to be proper if the following conditions are satisfied.
\begin{enumerate}[label=\arabic*)]
    \item $\alpha$ and $\beta$ are independent as elements of the group of totally positive units of $K$.
    \item $\{1,\alpha,\beta\}$ is a $\mathbb{Q}$-basis of $K$ and the coefficient of $1$ in the expansion of $\alpha\beta$ in the basis is negative.
\end{enumerate}
\end{defi}

The result \cite[Theorem 1]{thomasvasquez} provides the explicit form of a fundamental domain for the action on $\mathbb{R}^{3,+}$ of the subgroup $\langle\varepsilon_1,\varepsilon_2\rangle$ generated by a proper pair $(\varepsilon_1,\varepsilon_2)$ of totally positive units.

\begin{pro}\label{pro:ppidsmonogscf} Let $K$ be a totally real cubic field and let $(\varepsilon_1,\varepsilon_2)$ be a proper pair of totally positive units of $K$. Let $\alpha$ be an indecomposable of $K$. Then, there exists a totally positive unit $\eta$ such that 
\[
\eta\alpha\in\mathcal{D}(1,\varepsilon_1,\varepsilon_2)\cup\mathcal{D}(1,\varepsilon_1,\varepsilon_1\varepsilon_2^{-1}).
\]
\end{pro}

In this statement, the parallelepiped with edges $\ell_1,\ell_2,\ell_3\in K$ is defined as $$\mathcal{D}(\ell_1,\ell_2,\ell_3)=[0,1]\ell_1+[0,1]\ell_2+[0,1]\ell_3\subseteq\R.$$

\subsection{Simplest cubic fields}\label{sec:simpcubfields}

A simplest cubic field is a number field of the form $K=\mathbb{Q}(\rho)$, where $\rho$ is a root of the polynomial $$f(x)=x^3-ax^2-(a+3)x-1,\quad a\in\mathbb{Z}_{\geq-1}.$$ The family of simplest cubic fields was originally introduced by Shanks \cite{shanks1974}.

Let $\rho'$ and $\rho''$ denote the other roots of $f$.  When $a\geq7$, reordering these roots if necessary, we can assume that $$a+1<\rho<a+1+\frac{2}{a},\quad-1-\frac{1}{a}<\rho'<-1-\frac{1}{2a},\quad-\frac{1}{a+2}<\rho''<-\frac{1}{a+3}$$ (see \cite{lemmermeyerpetho}). We also have the explicit expressions $$\rho'=-1-\frac{1}{\rho}=a+2+a\rho-\rho^2\quad \text{and} \quad \rho''=-\frac{1}{1+\rho}=-2-(a+1)\rho+\rho^2.$$ In particular, $K/\mathbb{Q}$ is a Galois extension, and therefore $K$ is a totally real cyclic cubic number field. 

The discriminant of the polynomial $f$ is $\mathrm{disc}(f)=\Delta^2$, where $\Delta=a^2+3a+9$. If $\Delta$ is square-free, then $\mathcal{O}_K=\mathbb{Z}[\rho]$, and in particular $K$ is monogenic. The converse, however, does not hold in general. Instead, we have the following characterization for the monogenity of a simplest cubic field.

\begin{thm}[\cite{kashiosekigawa}, Corollary 1.6]\label{thm:charactmonog} The following are equivalent:
\begin{enumerate}[label=\arabic*)]
    \item\label{thm:charactmonog1} The field $K$ is monogenic.
    \item\label{thm:charactmonog2} We have $a\in\{-1,0,1,2,3,5,12,54,66,1259,2389\}$ or $\frac{\Delta}{\mathfrak{c}}$ is a cube.
    \item\label{thm:charactmonog3} We have $a\in\{-1,0,1,2,3,5,12,54,66,1259,2389\}$ or $a\not\equiv3,21\,(\mathrm{mod}\,27)$ and $v_p(\Delta)\not\equiv2\,(\mathrm{mod}\,3)$ for all $p\neq3$.
\end{enumerate}
\end{thm}

Note that a simplest cubic field $K$ with parameter $a\in\{-1,0,1,2,3,5,12,54,66,1259,2389\}$ is also defined by a different parameter $a'$ in the same list (see \cite[Table 1]{kashiosekigawa}). Hence, the presence of such a condition in \ref{thm:charactmonog2} and \ref{thm:charactmonog3} is due to the fact that, even if a value for the parameter in the list does not give rise to a power integral basis, there may be another value giving rise to one, and then $K$ is monogenic. Equivalently, if $K$ is not monogenic, then $a\notin\{-1,0,1,2,3,5,12,54,66,1259,2389\}$, so that $a$ is uniquely determined by $K$. 

On the other hand, taking square-roots at the relation \eqref{eq:discind}, we obtain $$\mathrm{ind}(\rho)=\frac{\Delta}{\mathfrak{c}},$$ where we have used the conductor-discriminant formula. Looking at \ref{thm:charactmonog2}, if $K$ is not monogenic, we have that $\mathrm{ind}(\rho)\neq1$.

To compute effectively the form of the discriminant, we can make use of the following description of the conductor.

\begin{pro}[\cite{kashiosekigawa}, Remark 1.5]\label{pro:formconductor} Let $K$ be a simplest cubic field with defining polynomial $f$ and let $\Delta=\mathrm{disc}(f)$. Denote $\Delta=bc^3$ with $b,c\in\Z_{>0}$ and $b$ cube-free. Then: $$\mathfrak{c}=\begin{cases}\underset{p\mid b}{\prod}p & \hbox{if }3\nmid a\hbox{ or }a\equiv12\,(\mathrm{mod}\,27),\\ 3^2\underset{\underset{p\neq3}{p\mid b}}{\prod}p & \hbox{otherwise}.\end{cases}$$
\end{pro}

\begin{rmk}\normalfont\label{rmk:3valconductor} If $3\nmid a$, we have that $\Delta=a^2+3a+9\equiv1\,(\mathrm{mod}\,3)$, and if $a\equiv12\,(\mathrm{mod}\,27)$, then $\Delta\equiv0\,(\mathrm{mod}\,27)$. In both cases, we see that $3\nmid\mathfrak{c}$. We deduce that the conductor of a simplest cubic field $K$ satisfies either that $3\nmid\mathfrak{c}$ or $v_3(\mathfrak{c})=2$.
\end{rmk}

Among the non-monogenic simplest cubic fields $K=\mathbb{Q}(\rho)$, the ones with $\mathrm{ind}(\rho)=3$ have been characterized (see \cite[Theorem 1.1]{giltinkova2025}).

\begin{thm}\label{thm:charactindex3} Let $K=\mathbb{Q}(\rho)$ be a non-monogenic simplest cubic field. The following statements are equivalent:
\begin{itemize}
    \item[1.] $\mathrm{ind}(\rho)=3$.
    \item[2.] $\Big\{1,\rho,\frac{1+\rho+\rho^2}{3}\Big\}$ is an integral basis of $K$.
    \item[3.] $a\equiv 3$ or $21\,(\mathrm{mod}\,27)$, $a>12$ and $\frac{\Delta}{27}$ is a square-free integer.
\end{itemize}
\end{thm}

Consider an integral basis $B_{n_1,n_2}^{j,k,l}$ as in \eqref{eq:genformintbasis} for a simplest cubic field $K$. In the case that $n_1=1$, necessarily $j=0$. Let us relabel $m=n_2$. We write $B_m(k,l)$ for the arising basis, so that \begin{equation}\label{eq:basiskl}
    B_m(k,l)=\Big\{1,\rho,\frac{k+l\rho+\rho^2}{m}\Big\}.
\end{equation} This situation occurs, for instance, when $m$ is a prime number. With this notation, Theorem \ref{thm:charactindex3} gives that the simplest cubic fields $K=\mathbb{Q}(\rho)$ with $\mathrm{ind}(\rho)=3$ are those that admit integral basis $B_3(1,1)$.

Kala and the second author \cite{kalatinkova} applied their method, outlined in Proposition \ref{pro:ppidsmonogscf}, for a simplest cubic field $K=\mathbb{Q}(\rho)$ with $\mathcal{O}_K=\mathbb{Z}[\rho]$. In this case, $B_c=\{1,\rho,\rho^2\}$ is an integral basis of $K$. Moreover, $\varepsilon_1=\rho^2$ and $\varepsilon_2=(\rho'')^{-2}$ form a proper pair of totally positive units. Therefore, Proposition \ref{pro:ppidsmonogscf} implies that the indecomposables of $K$ belong, up to multiplication by totally positive units, to the set of $\mathbb{Z}$-lattice points in either of the parallelepipeds \begin{equation}\label{eq:parallelepipeds}
    \mathcal{D}_1\coloneqq\mathcal{D}(1,\rho^2,(\rho'')^{-2}),\,\quad\mathcal{D}_2\coloneqq\mathcal{D}(1,\rho^2,(\rho')^{-2}).
\end{equation} The third edges at each parallelepiped are $(\rho'')^{-2}=1+2\rho+\rho^2$ and $(\rho')^{-2}=-(a+1)-(a^2+3a+3)\rho+(a+2)\rho^2$, respectively. Among these, they identified the indecomposables.

\begin{thm}[\cite{kalatinkova}, Theorem 1.2]\label{thm:kalatinkova}
Let $K=\Q(\rho)$ be a simplest cubic field.
Up to multiplication by totally positive units, the indecomposables in the order $\mathbb{Z}[\rho]$ of $\Q(\rho)$ are $1$,
\begin{itemize}
    \item the element $1+\rho+\rho^2$, with minimal trace $2$,
    \item the elements in the set $$\blacktriangle=\{-v-w\rho+(v+1)\rho^2\,|\,0\leq v\leq a,\,v(a+2)+1\leq w\leq (v+1)(a+1)\},$$ all of which have minimal trace $1$.
\end{itemize}
\end{thm}

Even though this result is proved in \cite{kalatinkova} under the assumption that $\O=\Z[\rho]$, its proof as in the statement above is immediate from that case. Note that the conditions for a proper pair of units do not depend on the ring of integers, so for any simplest cubic field $K$, $\varepsilon_1=\rho^2$, $\varepsilon_2=(\rho'')^{-2}$ form a proper pair of totally positive units of $K$, and the two parallelepipeds $\mathcal{D}_1$, $\mathcal{D}_2$ from \eqref{eq:parallelepipeds} also contain the indecomposables of $K$. We keep this notation for the two parallelepipeds throughout all the paper. 

\section{Simplest cubic fields with prime index}\label{sec:scfprimeindex}

In this section, we study the simplest cubic fields $K=\mathbb{Q}(\rho)$ with $\mathrm{ind}(\rho)=p$, where $p\neq 3$ is a prime number. Eventually, we will obtain that actually $p>3$ and $p\equiv1\,(\mathrm{mod}\,3)$.

\subsection{Characterization of $\mathrm{ind}(\rho)=p$}

Throughout all this section, $p$ will be a prime number different from $3$. The first basic remark is that the simplest cubic fields $K=\mathbb{Q}(\rho)$ with $\mathrm{ind}(\rho)=p$ are just the simplest cubic fields with integral basis $B_p(k,l)$.

\begin{pro}\label{pro:indintbasisequiv} Let $K=\mathbb{Q}(\rho)$ be a simplest cubic field. Then $\mathrm{ind}(\rho)=p$ if and only if there are $k,l\in\mathbb{Z}$ such that $K$ has integral basis $B_p(k,l)$.
\end{pro}
\begin{proof}
From the discussion at the previous section, we know that $K$ admits an integral basis of the form $B_{n_1,n_2}^{j,k,l}$. If $\mathrm{ind}(\rho)=p$, we have that $n_1n_2=p$ with $n_1\mid n_2$, so $n_1=1$ and $n_2=p$. Then $j=0$, so $K$ has integral basis $B_p(k,l)$. Conversely, if $K$ has integral basis of the form $B_p(k,l)$, the equality $\mathrm{ind}(\rho)=p$ is immediate from the definition of module index.
\end{proof}

Note that if $K$ has integral basis $B_p(k,l)$, it also has integral basis $B_p(k',l')$ with $k\equiv k'\,(\mathrm{mod}\,p)$ and $l\equiv l'\,(\mathrm{mod}\,p)$. Actually, these parameters are unique modulo $p$.

\begin{pro}\label{pro:uniquekl} Let $K$ be a simplest cubic field with integral basis $B_p(k,l)$ for $k,l\in\mathbb{Z}$.
Then, $K$ does not admit an integral basis $B_p(k',l')$ for another pair $(k',l')$ with $k\not\equiv k'\,(\mathrm{mod}\,p)$ or $l\not\equiv l'\,(\mathrm{mod}\,p)$.
\end{pro}
\begin{proof}
We start with the assumption that $K$ has integral basis $B_p(k,l)$, so that $\frac{k+l\rho+\rho^2}{p}\in\mathcal{O}_K$. Let $(k',l')$ be a pair of integer numbers such that $\frac{k'+l'\rho+\rho^2}{p}$ belongs to $\mathcal{O}_K$ as well. Then, so does their difference $$\frac{k'-k+(l'-l)\rho}{p}\in\mathcal{O}_K.$$ Let us call $c=k'-k$ and $d=l'-l$. Then there are unique $x_1,x_2,x_3\in\mathbb{Z}$ such that $$\frac{c+d\rho}{p}=x_1+x_2\rho+x_3\frac{k+l\rho+\rho^2}{p}.$$ Using the uniqueness of coordinates with respect to the integral basis, we obtain that $x_3=0$, whence $x_1=\frac{c}{p}$ and $x_2=\frac{d}{p}$. Hence $c$ and $d$ are multiples of $p$, meaning that $k\equiv k'\,(\mathrm{mod}\,p)$ and $l\equiv l'\,(\mathrm{mod}\,p)$.
\end{proof}

From now on, we will always take the residue classes $0\leq k,l\leq p-1$, so that Proposition \ref{pro:uniquekl} gives the uniqueness of $k$ and $l$. In fact, from Proposition \ref{pro:existkl} below it will follow that $k,l\neq0$, so that we have $1\leq k,l\leq p-1$.

It can be checked, for instance using mathematical software, that the minimal polynomial of $\frac{k+l\rho+\rho^2}{p}$ is $$x^3-\frac{h_1}{p}x^2+\frac{h_2}{p^2}x-\frac{h_3}{p^3},$$ where \begin{equation}\label{eq:polynhi}
    \begin{split}
        h_1=h_1(k,l)&=a^2+(l+2)a+3k+6, \\
        h_2=h_2(k,l)&=(2k-l+1)a^2+(-l^2+2kl+4k-3l+4)a+3k^2-3l^2+12k-3l+9, \\
        h_3=h_3(k,l)&=(k^2-kl+k)a^2+(k^2l-kl^2+2k^2+l^2-3kl+4k-l)a+k^3+l^3\\&\hspace{1cm}-3kl^2+6k^2-3kl+9k-3l+1.
    \end{split}
\end{equation}
Then, the pair $(k,l)$ is just the solution of the system of congruence equations
\begin{equation} \label{eq:coeffmin}
h_i(k,l)\equiv0\,(\mathrm{mod}\,p^i),\quad i\in\{1,2,3\}.
\end{equation}

From the characterization at Theorem \ref{thm:charactindex3}, it follows that if a simplest cubic field has root with index $3$, then $27\mid\Delta$. In the case of index $p\neq3$, we have the following.

\begin{lem}\label{lem:sqdivdiscr} Let $K=\mathbb{Q}(\rho)$ be a simplest cubic field and let $p\neq3$ be a prime number. If $\mathrm{ind}(\rho)=p$, then $v_p(\Delta)=2$.
\end{lem}
\begin{proof}
The hypothesis that $\mathrm{ind}(\rho)=p$ gives that $\Delta=p\mathfrak{c}$. Write $\Delta=bc^3$ with $b,c\in\mathbb{Z}_{>0}$ coprime and $b$ cube-free. Then $p\mid b$ or $p\mid c$. In this last case, we have that $v_p(\Delta)\geq 3$, so $v_p(\mathfrak{c})\geq2$. By Proposition \ref{pro:formconductor}, necessarily $p=3$, which contradicts our assumption. Therefore $p\mid b$, whence $v_p(\mathfrak{c})=1$ and then $v_p(\Delta)=2$.
\end{proof}

The converse to Lemma \ref{lem:sqdivdiscr} does not hold in general. For instance, for the simplest cubic field $K=\mathbb{Q}(\rho)$ with $a=678$, we have that $v_7(\Delta)=2$, but $K$ admits integral basis $B_{21}(4,10)$, from which it follows that $\mathrm{ind}(\rho)=21$. 

Under the assumption $p^2\mid\Delta$ (with no restriction on $\mathrm{ind}(\rho)$), we can determine explicit values for $k$ and $l$.

\begin{pro}\label{pro:existkl} Let $K=\mathbb{Q}(\rho)$ be a simplest cubic field and suppose that there is a prime number $p\neq3$ such that $p^2\mid\Delta$. Then, there exist integer numbers $k,l\in\mathbb{Z}$ such that $\frac{k+l\rho+\rho^2}{p}\in\mathcal{O}_K$. Namely, one can take \begin{equation}\label{eq:klval}
    k\equiv-(a-3)(2a+3)^{-1}\,(\mathrm{mod}\,p),\quad l\equiv(2a+12)(2a+3)^{-1}\,(\mathrm{mod}\,p),
\end{equation} where $(2a+3)^{-1}$ is the modular inverse of $2a+3$ modulo $p$.
\end{pro}
\begin{proof}
Since $p\neq 3$, there is $r\in\mathbb{Z}$ such that $a\equiv3r\,(\mathrm{mod}\,p^2)$. 

Define $\theta\coloneqq\frac{(\rho-r)^2}{p}$. We claim that $\theta\in\mathcal{O}_K$. Let $g(x)\coloneqq f(x+r)\in\Q[x]$. We have that
\[
g(x)=x^3+(3r-a)x^2+(3r^2-2ar-(a+3))x+r^3-ar^2-(a+3)r-1.
\]
All the coefficients but the first one are divisible by $p^2$. Indeed, for the one of $x^2$ is trivial. For the other ones,
\[
3(3r^2-2ar-(a+3))\equiv-\Delta\equiv0\,(\mathrm{mod}\,p^2),
\]
\[
27(r^3-ar^2-(a+3)r-1)\equiv-(2a+3)\Delta\equiv0\,(\mathrm{mod}\,p^2).
\]
Thus, there is $H\in\mathbb{Z}[x]$ such that $g(x)=x^3+p^2H(x)$. On the other hand, we have $g(\rho-r)=f(\rho)=0$. We obtain that $(\rho-r)^3=-p^2H(\rho-r)$. Then, 
\[
\theta^3=\frac{(\rho-r)^6}{p^3}=\frac{p^4H(\rho-r)^2}{p^3}=pH(\rho-r)^2\in\mathbb{Z}[\rho].
\]
Hence $\theta^3\in\mathcal{O}_K$, whence it follows that $\theta\in\O_K$ as well, obtaining the claim. 

Note that
\[
\theta=\frac{(\rho-r)^2}{p}=\frac{r^2-2r\rho+\rho^2}{p}.
\]
Let us take $k,l\in\Z$ such that $k\equiv r^2\,(\mathrm{mod}\,p)$ and $l\equiv-2r\,(\mathrm{mod}\,p)$. Then, $\theta-\frac{k+l\rho+\rho^2}{p}\in\mathbb{Z}[\rho]$, so $\frac{k+l\rho+\rho^2}{p}\in\mathcal{O}_K$.

Finally, we express $k$ and $l$ as in the statement. If $2a+3\equiv0\,(\mathrm{mod}\,p)$, then $a\equiv-3\cdot2^{-1}\,(\mathrm{mod}\,p)$, and replacing in the congruence $a^2+3a+9\equiv0\,(\mathrm{mod}\,p)$ gives that $27\equiv0\,(\mathrm{mod}\,p)$, which is a contradiction because $p\neq3$. Then $2a+3\not\equiv0\,(\mathrm{mod}\,p)$. Thus, it suffices to proof that $(2a+3)k\equiv-(a-3)\,(\mathrm{mod}\,p)$ and $(2a+3)l\equiv2a+12\,(\mathrm{mod}\,p)$. 

We know that $\Delta\equiv0\,(\mathrm{mod}\,p^2)$, but also $$\Delta=a^2+3a+9\equiv(3r)^2+9r+9=9(r^2+r+1)\,(\mathrm{mod}\,p^2).$$ Since $p>3$, we get $r^2+r+1\equiv0\,(\mathrm{mod}\,p)$, so $r^3\equiv1\,(\mathrm{mod}\,p)$. Now, \begin{equation*}
    \begin{split}
        (2a+3)k&\equiv(6r+3)r^2=3(2r^3+r^2)
        \\&=3(2+r^2)
        \\&=3(1-r)=3-3r
        \\&\equiv3-a\,(\mathrm{mod}\,p).
    \end{split}
\end{equation*} Similarly, \begin{equation*}
    \begin{split}
        (2a+3)l&\equiv(2a+3)(-2r)
        \\&=-12r^2-6r=-6(2r^2+r)
        \\&\equiv-6(-r-2)=6r+12
        \\&\equiv2a+12\,(\mathrm{mod}\,p).
    \end{split}
\end{equation*} This concludes the proof.
\end{proof}

Recall that the values $k$ and $l$ are unique when $\mathrm{ind}(\rho)=p$. This allows to refine the characterization of the condition $\mathrm{ind}(\rho)=p$  from Proposition \ref{pro:indintbasisequiv} by giving the explicit form of an integral basis. Moreover, we can give another characterization of that condition in terms of $\Delta$.

\begin{pro}\label{pro:charactintbasis} Let $K=\mathbb{Q}(\rho)$ be a simplest cubic field. The following statements are equivalent:
\begin{enumerate}[label=\arabic*)]
    \item\label{pro:charactintbasis1} $\mathrm{ind}(\rho)=p$.
    \item\label{pro:charactintbasis2} $B_p(k,l)$ is an integral basis of $K$ for $k$ and $l$ as in \eqref{eq:klval}.
    \item\label{pro:charactintbasis3} There is some $d\in\mathbb{Z}$ square-free and coprime to $3p$ such that $\Delta=p^2d$ or $\Delta=9p^2d$.
\end{enumerate}
\end{pro}
\begin{proof}
Suppose that $\mathrm{ind}(\rho)=p$. By Propositions \ref{pro:indintbasisequiv} and \ref{pro:uniquekl}, there are integers $k,l\in\mathbb{Z}$ uniquely determined modulo $p$ such that $K$ has integral basis $B_p(k,l)$. On the other hand Lemma \ref{lem:sqdivdiscr} gives that $v_p(\Delta)=2$. In particular $p^2\mid\Delta$, so by Proposition \ref{pro:existkl}, $k$ and $l$ are as in \eqref{eq:klval}. The converse is immediate from Proposition \ref{pro:indintbasisequiv}. This proves the equivalence between \ref{pro:charactintbasis1} and \ref{pro:charactintbasis2}.

The implication from \ref{pro:charactintbasis1} to \ref{pro:charactintbasis3} is straightforward: if $\mathrm{ind}(\rho)=p$, then $p\mid\Delta$, and from the description of the conductor in Proposition \ref{pro:formconductor} and Remark \ref{rmk:3valconductor}, we see that $\Delta=p^2d$ or $9p^2d$ for some square-free integer $d$ coprime to $3p$, the value of $d$ depending on which one of the two possible descriptions of $\mathfrak{c}$ occurs. 

Finally, we prove that \ref{pro:charactintbasis3} implies \ref{pro:charactintbasis1}. Suppose that $\Delta=p^2d$ or $\Delta=9p^2d$ for some square-free integer $d$ coprime to $3p$. We shall check the $q$-adic valuations of $\Delta$ and $\mathfrak{c}$, whence \ref{pro:charactintbasis1} will follow through the equality $\mathrm{ind}(\rho)=\frac{\Delta}{\mathfrak{c}}$. First, we take $q=3$. From Proposition \ref{pro:formconductor}, we have that $v_3(\mathfrak{c})\in\{0,2\}$. By the hypothesis, $v_3(\Delta)\in\{0,2\}$ as well. If $v_3(\Delta)=0$, necessarily $v_3(\mathfrak{c})=0$. Otherwise $v_3(\Delta)=2$, whence $3\mid a$. If we had $a\equiv12\,(\mathrm{mod}\,27)$, then $27\mid\Delta$, which contradicts our assumption. Once again by Proposition \ref{pro:formconductor}, we get $v_3(\mathfrak{c})=2$. In both cases, we have $v_3(\Delta)=v_3(\mathfrak{c})$, so $v_3(\mathrm{ind}(\rho))=0$. Next, assume that $q=p$. Since $p\neq 3$, the hypothesis yields $v_p(\Delta)=2$. In particular, $p\mid\mathfrak{c}$ with $p\neq 3$, so $v_p(\mathfrak{c})=1$ and $v_p(\mathrm{ind}(\rho))=1$. Finally, suppose that $q\neq 3$ and $q\neq p$, or equivalently, $q$ is coprime with $3p$. If $q\nmid\Delta$, then it does not divide $\mathfrak{c}$ neither. Let us assume that $q\mid\Delta$. From the hypothesis on $\Delta$, it follows immediately that $v_q(\Delta)=1$ and $q\mid d$. Let $b$ be defined as in Proposition \ref{pro:formconductor}, that is, the cube-free part of $\Delta$. Since $d$ is square-free and coprime to $3$ and divides $\Delta$, $d\mid b$. Then, $q\mid b$ and $v_q(\mathfrak{c})=1$. Then $v_q(\mathrm{ind}(\rho))=0$ in any case. All together, it follows that $\mathrm{ind}(\rho)=p$.
\end{proof}

For the rest of the paper, we shall denote $B_p(k,l)=\{g_1,g_2,g_3\}$, that is, $g_1=1$, $g_2=\rho$ and $g_3=\frac{k+l\rho+\rho^2}{p}$ (with $k$ and $l$ as in Proposition \ref{pro:existkl}).

We see another consequence of Proposition \ref{pro:existkl}.

\begin{coro}\label{coro:pdividesindex} If $K=\mathbb{Q}(\rho)$ is a simplest cubic field for which $v_p(\Delta)\geq2$, then $p\mid\mathrm{ind}(\rho)$.
\end{coro}
\begin{proof}
The hypothesis that $v_p(\Delta)\geq2$ implies that $p^2\mid\Delta$. By Proposition \ref{pro:existkl}, there are $1\leq k,l\leq p-1$ such that $\frac{k+l\rho+\rho^2}{p}\in\mathcal{O}_K$. Now, fix an integral basis $B_{n_1,n_2}(j,k',l')$ as \eqref{eq:basiskl} at $K$. Then there are unique $x_1,x_2,x_3\in\mathbb{Z}$ such that $$\frac{k+l\rho+\rho^2}{p}=x_1+x_2\frac{j+\rho}{n_1}+x_3\frac{k'+l'\rho+\rho^2}{n_2}.$$ Equating at the third coordinate with respect to the $\mathbb{Q}$-basis $\{1,\rho,\rho^2\}$, we obtain $\frac{x_3}{n_2}=\frac{1}{p}$, giving that $x_3=\frac{n_2}{p}\in\mathbb{Z}$, whence $p\mid n_2$. The fact that $n_1n_2=\mathrm{ind}(\rho)$ now implies that $p\mid\mathrm{ind}(\rho)$ as claimed.
\end{proof}

\begin{rmk}\normalfont\label{rmk:pdividesindex} In particular, if $v_p(\Delta)=2$ then $p\mid\mathrm{ind}(\rho)$, so Corollary \ref{coro:pdividesindex} can be seen as a partial converse for Lemma \ref{lem:sqdivdiscr}.
\end{rmk}

\subsection{Possible values of $p$}

Next, let us study the existence of simplest cubic fields with prime index $p\neq3$. We may interpret the condition that $p^2\mid\Delta$ as an equation $a^2+3a+9\equiv0\,(\mathrm{mod}\,p^2)$ in $a$. Then, in order to show the existence of a simplest cubic field with integral basis $B_p(k,l)$, we need this equation to be solvable. Let us call $h(x)=x^2+3x+9$. If the equation is solvable, $h$ has two simple roots modulo $p$, so by Hensel's lemma they lift to two simple roots modulo $p^2$. We conclude that for a prime $p$ such that the congruence equation above is solvable, there is a simplest cubic field with integral basis $B_p(k,l)$ for exactly two values of $a$ modulo $p^2$. In the following, we provide a clean characterization of the solvability for the congruence equation.

\begin{lem}\label{lem:solveq} Let $p\neq3$ be a prime number. The equation $a^2+3a+9\equiv0\,(\mathrm{mod}\,p^2)$ is solvable if and only if $p\equiv1\,(\mathrm{mod}\,3)$.
\end{lem}
\begin{proof}
For $p=2$, it is immediate that $a^2+3a+9\equiv0\,(\mathrm{mod}\,p^2)$ is not solvable and $p\not\equiv1\,(\mathrm{mod}\,3)$, so the statement holds in this case. Suppose that $p>3$. We have that $\mathrm{disc}(h)=-27$, so the equation is solvable only if $-27$ is a square modulo $p$. By quadratic reciprocity, we have $$\genfrac(){}{0}{-27}{p}=\genfrac(){}{0}{p}{3}.$$ This is equal to $1$ if and only if $p\equiv1\,(\mathrm{mod\,3})$.
\end{proof}

\begin{rmk}\normalfont\label{rmk:othera} If $a\in\mathbb{Z}$ is such that $a^2+3a+9\equiv0\,(\mathrm{mod}\,p^2)$, the other solution of this equation in congruences is the class of $a^2+2a+6$ modulo $p^2$, that is, $(a^2+2a+6)^2+3(a^2+2a+6)+9\equiv0\,(\mathrm{mod}\,p^2)$.
\end{rmk}

\begin{pro}\label{pro:1mod3} For each prime number $p\neq3$, there is a non-monogenic simplest cubic field $K=\mathbb{Q}(\rho)$ with $\mathrm{ind}(\rho)=p$ if and only if $p\equiv1\,(\mathrm{mod}\,3)$. 
\end{pro}
\begin{proof}
Assume that $K=\mathbb{Q}(\rho)$ is a simplest cubic field with $\mathrm{ind}(\rho)=p$. Then we know that $p^2\mid\Delta$, so the equation $a^2+3a+9\equiv0\,(\mathrm{mod}\,p^2)$ is solvable. By Lemma \ref{lem:solveq}, we deduce that $p\equiv1\,(\mathrm{mod}\,3)$. Conversely, assume that $p\equiv1\,(\mathrm{mod}\,3)$. Then the equation $a^2+3a+9\equiv0\,(\mathrm{mod}\,p^2)$ has two solutions, namely it is satisfied for two values of $a$ modulo $p^2$. Given $a\in\mathbb{Z}$, let us call $\Delta(a)=a^2+3a+9$. Suppose that for $a_0\in\mathbb{Z}$ we have $\Delta(a_0)\equiv0\,(\mathrm{mod}\,p^2)$. Defining $a_k=a_0+kp^2$, we have $\Delta(a_k)\equiv0\,(\mathrm{mod}\,p^2)$ for all such $k$. Let us call $F(k)=\frac{\Delta(a_k)}{p^2}$ for each $k\in\mathbb{Z}$. We can regard $F(k)$ as a quadratic polynomial in $k$; namely $$F(k)=p^2k^2+(2a_0+3)k+\frac{\Delta(a_0)}{p^2}.$$ Since $F$ mod $p^2$ is a non-constant linear polynomial, there is $r\in\mathbb{Z}$ such that $F(r)\not\equiv0\,(\mathrm{mod}\,p)$. For each $n\in\mathbb{N}$, call $G(n)=F(r+pn)$. We shall apply \cite[Proposition 2.2]{spearmanwilliams2001} so as to prove that $G(n)$ takes infinitely many square-free values. A straightforward computation yields
\[
G(n)=p^4n^2+p(2a_0+3+2rp^2)n+F(r).
\] Since $p\nmid F(r)$, the coefficients of $G(n)$ have collective greatest common divisor equal to $1$. On the other hand, \begin{equation*}
    \begin{split}
        \mathrm{disc}(G)&=p^2(2a_0+3+2rp^2)^2-4p^4F(r)
        \\&=p^2((2a_0+3)^2+4p^4r^2+4(2a_0+3)p^2r)-4p^4F(r)
        \\&=p^2((2a_0+3)^2+4p^2(p^2r^2+(2a_0+3)r))-4p^4F(r)
        \\&=p^2((2a_0+3)^2-4\Delta(a_0)+4p^2F(r))-4p^4F(r)
        \\&=-27p^2+4p^4F(r)-4p^4F(r)
        \\&=-27p^2\neq0.
    \end{split}
\end{equation*} 

Then, the hypotheses of the aforementioned result are satisfied, so $G(n)$ indeed takes infinitely many square-free values. In particular, there is $n\in\mathbb{Z}$ such that, calling $k=r+pn$, $G(n)=F(k)=\frac{\Delta(a_k)}{p^2}$ is square-free and $a\coloneqq a_k\notin\{-1,0,1,2,3,5,12,54,66,1259,2389\}$. Let $K$ be the simplest cubic field with parameter $a$. Let us show that the third equivalent condition at Proposition \ref{pro:charactintbasis} is satisfied, whence $\mathrm{ind}(\rho)=p$ will follow. Let $d\coloneqq\frac{\Delta(a_k)}{p^2}$, which is a square-free integer. Then $d=G(n)\equiv F(r)\,(\mathrm{mod}\,p)$ and $p\nmid F(r)$, so $p\nmid d$ as well. If $3\mid d$, then $3\mid\Delta(a_k)=a_k^2+3a_k+9$, whence $9\mid\Delta(a_k)$, but this contradicts that $d$ is square-free. We obtain that $\Delta(a_k)=p^2d$ with $d$ square-free and coprime to $3p$. Hence, $\mathrm{ind}(\rho)=p$ follows.

Finally, we apply Theorem \ref{thm:charactmonog} to conclude that $K$ is non-monogenic.
\end{proof}

\begin{rmk}\normalfont We have assumed that $p\neq 3$ and have obtained that there are simplest cubic fields $K=\mathbb{Q}(\rho)$ with $\mathrm{ind}(\rho)=p$ exactly in the cases that $p\equiv1\,(\mathrm{mod}\,3)$. In particular, $p>3$.
\end{rmk}

Given a prime $p>3$ with $p\equiv1\,(\mathrm{mod}\,3)$, we can determine the family of simplest cubic fields with integral basis $B_p$ as follows:
\begin{itemize}
    \item We find the two values of $a$ modulo $p^2$ for which $a^2+3a+9\equiv0\,(\mathrm{mod}\,p^2)$.
    \item For each of those values, we find a pair $(k,l)\in\Z_p^2$ with the property that $\frac{k+l\rho+\rho^2}{p}\in\O_K$.
\end{itemize}

We will refine this procedure in Section \ref{sec:relpam}.

In Table \ref{tab:avalues}, we show the two values of $a$ for which there is a simplest cubic field with integral basis $B_p$, for some low values of $p>3$, $p\equiv1\,(\mathrm{mod}\,3)$. 

\begin{table}
\begin{center}
\begin{tabular}{|c|c|c|} \hline
    $p$ & Values of $a$ mod $p^2$ & $(k,l)$ \\ \hline
    \multirow{2}{*}{$7$} & $5$ & $(2,6)$ \\ \cline{2-3}
    & $41$ & $(4,3)$ \\ \hline
    \multirow{2}{*}{$13$} & $66$ & $(3,8)$ \\ \cline{2-3}
    & $100$ & $(9,7)$ \\ \hline
    \multirow{2}{*}{$19$} & $154$ & $(11,5)$ \\ \cline{2-3}
    & $204$ & $(7,16)$ \\ \hline
    \multirow{2}{*}{$31$} & $356$ & $(25,21)$ \\ \cline{2-3}
    & $602$ & $(5,12)$ \\ \hline
    \multirow{2}{*}{$37$} & $374$ & $(10,22)$ \\ \cline{2-3}
    & $992$ & $(26,17)$ \\ \hline
    \multirow{2}{*}{$43$} & $577$ & $(36,31)$ \\ \cline{2-3}
    & $1269$ & $(6,14)$ \\ \hline
\end{tabular}
\hspace{0.5cm}
\begin{tabular}{|c|c|c|} \hline
    $p$ & Values of $a$ mod $p^2$ & $(k,l)$ \\ \hline
    \multirow{2}{*}{$61$} & $1259$ & $(47,35)$ \\ \cline{2-3}
    & $2459$ & $(13,28)$ \\ \hline
    \multirow{2}{*}{$67$} & $2097$ & $(37,9)$ \\ \cline{2-3}
    & $2389$ & $(29,60)$ \\ \hline
    \multirow{2}{*}{$73$} & $1265$ & $(64,57)$ \\ \cline{2-3}
    & $4061$ & $(8,18)$ \\ \hline
    \multirow{2}{*}{$79$} & $1096$ & $(55,33)$ \\ \cline{2-3}
    & $5142$ & $(23,48)$ \\ \hline
    \multirow{2}{*}{$97$} & $4451$ & $(35,72)$ \\ \cline{2-3}
    & $4955$ & $(61,27)$ \\ \hline
    \multirow{2}{*}{$103$} & $271$ & $(46,94)$ \\ \cline{2-3}
    & $10335$ & $(56,11)$ \\ \hline
\end{tabular} 
\caption{Families of simplest cubic fields with integral basis $B_p$ for $7\leq p\leq 103$} \label{tab:avalues}
\end{center}
\end{table}

\subsection{Relations between the parameters}\label{sec:relpam}

Let us fix a prime $p>3$ with $p\equiv1\,(\mathrm{mod}\,3)$. The explicit form of the parameters $k,l$ given at \eqref{eq:klval} allows to deduce relations that will be useful later on.

\begin{pro}\label{pro:l-2k} Let $K$ be a simplest cubic field with integral basis $B_p(k,l)$, $1\leq k,l\leq p-1$. Then $$l\equiv2k+2\,(\mathrm{mod}\,p).$$ As a consequence:
\begin{enumerate}[label=\arabic*)]
    \item If $l$ is even, then $l=2k+2$.
    \item If $l$ is odd, then $l=2k+2-p$.
\end{enumerate}
\end{pro}
\begin{proof}
We have that $k\equiv-(a-3)(2a+3)^{-1}\,(\mathrm{mod}\,p)$ and $l\equiv(2a+12)(2a+3)^{-1}\,(\mathrm{mod}\,p)$, so $$l-2k\equiv(4a+6)(2a+3)^{-1}\equiv2\,(\mathrm{mod}\,p).$$ 

For the last part, note that since $1\leq k,l\leq p-1$, we have that $3-2p\leq l-2k\leq p-3$, and since $l-2k\equiv2\,(\mathrm{mod}\,p)$, necessarily $l-2k\in\{2-p,2\}$. Then the statement follows immediately.
\end{proof}

Proposition \ref{pro:l-2k} means that $l$ is completely determined from $k$, and viceversa. Thus, each time we have identified a simplest cubic field with a pair $(k,l)$ with $1\leq k,l\leq p-1$, the parameter $k$ alone is enough for such an identification.

Further relations can be deduced arguing similarly.

\begin{pro}\label{pro:propskl} Let $K$ be a simplest cubic field with integral basis $B_p(k,l)$, $1\leq k,l\leq p-1$. Then
\begin{enumerate}[label=\arabic*)]
    \item\label{pro:propskl1} $k^2+k+1\equiv0\,(\mathrm{mod}\,p)$,
    \item\label{pro:propskl2} $l^2-2l+4\equiv0\,(\mathrm{mod}\,p)$,
    \item\label{pro:propskl3} $kl\equiv-2\,(\mathrm{mod}\,p)$,
    \item\label{pro:propskl4} $a+k+l+1\equiv0\,(\mathrm{mod}\,p)$.
\end{enumerate}
\end{pro}
\begin{proof}
Write $a$ for the integer parameter defining $K$.
\begin{enumerate}
    \item We have that $$k^2+k+1\equiv((-a+3)^2-(a-3)(2a+3)+(2a+3)^2)(2a+3)^{-2}=3\Delta(2a+3)^{-2}\equiv0\,(\mathrm{mod}\,p)$$ because $\Delta=a^2+3a+9$ is divisible by $p$.
    \item By Proposition \ref{pro:l-2k}, we have that $l\equiv2(k+1)\,(\mathrm{mod}\,p)$. In this case, \begin{equation*}
        \begin{split}
            l^2-2l+4&\equiv4(k+1)^2-4(k+1)+4\,(\mathrm{mod}\,p).
            \\&=4(k^2+2k+1-k-1+1)
            \\&=4(k^2+k+1)\equiv0\,(\mathrm{mod}\,p),
        \end{split}
    \end{equation*} where the last congruence follows from \ref{pro:propskl1}.
    \item In this case, we also combine Proposition \ref{pro:l-2k} with \ref{pro:propskl1} to get $$kl\equiv2k(k+1)\equiv-2\,(\mathrm{mod}\,p).$$
    \item As in \ref{pro:propskl1}, we replace $k$ and $l$ mod $p$ and operate: \begin{equation*}
        \begin{split}
            a+k+l+1&\equiv a-(a-3)(2a+3)^{-1}+(2a+12)(2a+3)^{-1}+1\,(\mathrm{mod}\,p)
            \\&\equiv a+(a+15)(2a+3)^{-1}+1\,(\mathrm{mod}\,p)
            \\&=(2a+3)^{-1}(a(2a+3)+a+15+2a+3)
            \\&=(2a+3)^{-1}(2a^2+6a+18)
            \\&=(2a+3)^{-1}2\Delta\equiv0\,(\mathrm{mod}\,p).
        \end{split}
    \end{equation*}
\end{enumerate}
\end{proof}

Since we are assuming that $p>3$, Proposition \ref{pro:propskl} \ref{pro:propskl1} implies that $k\neq 1$. From the identity $k^3-1=(k^2+k+1)(k-1)$ we deduce that $k^3\equiv1\,(\mathrm{mod}\,p)$. In other words, $k$ is one of the two primitive third roots of unity in $(\mathbb{Z}/p\mathbb{Z})^{\times}$. This is coherent with the fact that simplest cubic fields $K=\mathbb{Q}(\rho)$ with $\mathrm{ind}(\rho)=p$ have two possible values of the parameter modulo $p^2$. The two possible values for $k$ are obtained from these two values of $a$ by means of the relation at \eqref{eq:klval}.

We know that each time we fix a prime $p\equiv1\,(\mathrm{mod}\,3)$, there are two subfamilies of simplest cubic fields with root of index $p$, each of which correspond to a solution of the congruence equation $x^2+3x+9\equiv0\,(\mathrm{mod}\,p^2)$, or equivalently, to a primitive third root of unity in $(\mathbb{Z}/p\mathbb{Z})^{\times}$. We set notation for the situation in which we work with simplest cubic fields at these families.

\begin{defi} Let $K=\mathbb{Q}(\rho)$ be a non-monogenic simplest cubic field with $\mathrm{ind}(\rho)=p$. A \textit{companion simplest cubic field} for $K$ is a non-monogenic simplest cubic field $\overline{K}=\mathbb{Q}(\overline{\rho})$ with $\mathrm{ind}(\overline{\rho})=p$ and whose parameter $\overline{a}$ is such that $a$ and $\overline{a}$ are representatives of the two solutions of the congruence equation $x^2+3x+9\equiv0\,(\mathrm{mod}\,p^2)$. Let $1\leq k,l\leq p-1$ be such that $K$ has integral basis $B_p(k,l)$ and let $a$ be the parameter of $K$. We shall write $(\overline{k},\overline{l})$ for the pair such that $\overline{K}$ has integral basis $B_p(\overline{k},\overline{l})$.
\end{defi}

Recall from Remark \ref{rmk:othera} that $\overline{a}\equiv a^2+2a+6\,(\mathrm{mod}\,p)$. We can use this fact to rewrite $\overline{k}$ and $\overline{l}$ in terms of $a$; namely: $$\overline{k}\equiv-(a+6)(2a+3)^{-1}\,(\mathrm{mod}\,p),\quad \overline{l}\equiv(2a-6)(2a+3)^{-1}\,(\mathrm{mod}\,p).$$ 

Using similar techniques as in the proof of Proposition \ref{pro:propskl}, one can prove the following relations.

\begin{pro}\label{pro:companionparam} Let $p>3$ be a prime with $p\equiv1\,(\mathrm{mod}\,3)$ and let $K=\mathbb{Q}(\rho)$ be a simplest cubic field with integral basis $B_p(k,l)$, $1\leq k,l\leq p-1$. We have the following relations:
\begin{enumerate}[label=\arabic*)]
    \item\label{pro:companionparam1} $k+\overline{k}=p-1$, so $k$ and $\overline{k}$ are of the same parity.
    \item\label{pro:companionparam2} $l+\overline{l}=p+2$, so $l$ and $\overline{l}$ are of different parity.
    \item\label{pro:companionparam3} $k\overline{k}\equiv1\,(\mathrm{mod}\,p)$.
    \item\label{pro:companionparam4} $l\overline{l}\equiv4\,(\mathrm{mod}\,p)$.
    \item\label{pro:companionparam5} $k\overline{l}\equiv l\,(\mathrm{mod}\,p)$ (equivalently, $\overline{k}l\equiv\overline{l}\,(\mathrm{mod}\,p)$).
\end{enumerate}
\end{pro}

Note that, since $\overline{l}<p$, from \ref{pro:companionparam2} we get immediately that $l>2$. Repeating this argument in a companion simplest cubic field of $K$, we get $\overline{l}>2$. On the other hand, Proposition \ref{pro:companionparam} \ref{pro:companionparam3} yields that $k$ and $\overline{k}$ are mutually inverses modulo $p$. If $k=\overline{k}$, then $-a+3\equiv-a-6\,(\mathrm{mod}\,p)$, whence $p=3$, a contradiction. In addition, from Proposition \ref{pro:companionparam} \ref{pro:companionparam1} we can show that $k<\frac{p-1}{2}$ or $\overline{k}<\frac{p-1}{2}$. Indeed, in other case we would have that both are equal to $\frac{p-1}{2}$, but $k\neq\overline{k}$. In summary, $$2\leq\mathrm{min}(k,\overline{k})\leq\frac{p-3}{2},\quad\frac{p+1}{2}\leq\mathrm{max}(k,\overline{k})\leq p-3.$$ This symmetry between a simplest cubic field and a companion will be recurrently used in the sequel. Another important remark is that from Proposition \ref{pro:propskl} \ref{pro:propskl1} we have that $k^3\equiv1\,(\mathrm{mod}\,p)$. Together with Proposition \ref{pro:companionparam} \ref{pro:companionparam3}, we get $\overline{k}\equiv k^2\,(\mathrm{mod\,p})$.

\section{Indecomposables at the first parallelepiped}\label{sec:firstparall}

For the whole of this section, let $p>3$ be a prime with $p\equiv1\,(\mathrm{mod}\,3)$ and let $K=\mathbb{Q}(\rho)$ be a simplest cubic field with $\mathrm{ind}(\rho)=p$. In addition, let $1\leq k,l\leq p-1$ be such that $K$ has integral basis $B_p(k,l)$. In order to allocate the indecomposables of $K$, we follow the method from Proposition \ref{pro:ppidsmonogscf} with the variation introduced at \cite{giltinkova2025}. 

In this case, $B_c=\{1,\rho,\rho^2\}$ is not an integral basis, so if we consider the identification $\sigma\colon K\longrightarrow\mathbb{Q}^3$ given by $\sigma(x_1+x_2\rho+x_3\rho^2)=(x_1,x_2,x_3)$, there might be indecomposables $\alpha\in\mathcal{O}_K$ such that $\sigma(\alpha)\notin\mathbb{Z}^3$. It is well known that $\mathrm{ind}(\rho)\mathcal{O}_K\subset\mathbb{Z}[\rho]$. Thus, the image by $\sigma$ of an indecomposable of $K$ must lie in the intersection of $\frac{1}{\mathrm{ind}(\rho)}\mathbb{Z}^3$ with either of the parallelepipeds $\mathcal{D}_1$ or $\mathcal{D}_2$ from \eqref{eq:parallelepipeds}. We give the name \textbf{lattice points} for the elements in such an intersection. In \cite[Section 4]{giltinkova2025}, the authors followed this strategy to find the lattice points in $\mathcal{D}_1$ in the case that $\mathrm{ind}(\rho)=3$. 

In this section we study the indecomposables of $K$ at $\mathcal{D}_1^*\cap\mathcal{O}_K$. Concretely we will prove Theorems \ref{thm:indec1stparall} and \ref{thm:asymptotic1stparall}. In order to avoid technical difficulties, we shall assume that $K$ is not monogenic, so $a$ is uniquely determined by $K$ (namely, $a\notin\{-1,0,1,2,3,5,12,54,66,1259,2389\}$). Note that this assumption covers all but finitely many (in fact, just a few) simplest cubic fields. Looking at \cite[Table 1]{kashiosekigawa}, we see that, under the assumption $p>3$, we have $a\geq 41$. 

\subsection{Lattice points}\label{sec:searchfirstparall}

From now on, we identify elements of $K$ with their image by the embedding $\sigma$, so that $x_1+x_2\rho+x_3\rho^2=(x_1,x_2,x_3)$ for all $x_1,x_2,x_3\in\Q$. We shall determine all the lattice points at the first parallelepiped, that is, the points in the intersection $(\frac{1}{p}\mathbb{Z}^3)\cap\mathcal{D}_1$, and among these, we shall find the ones that correspond to elements of $\mathcal{O}_K$. 

\begin{lem}\label{lem:lattice1stparall} Let $K=\mathbb{Q}(\rho)$ be a non-monogenic simplest cubic field with $\mathrm{ind}(\rho)=p$. The coordinates of an element $\alpha=\frac{1}{p}(m,n,o)\in\Big(\frac{1}{p}\mathbb{Z}^3\Big)\cap\mathcal{D}_1$ with respect to the edges of $\mathcal{D}_1$ are $$t_1=\frac{2m-n}{2p},\quad t_2=\frac{2o-n}{2p},\quad t_3=\frac{n}{2p}.$$ Moreover, $0\leq n\leq 2p$ and $\frac{n}{2}\leq m,o\leq\frac{n}{2}+p$.
\end{lem}
\begin{proof}
Fix $\alpha=\frac{1}{p}(m+n\rho+o\rho^2)\in\Big(\frac{1}{p}\mathbb{Z}^3\Big)\cap\mathcal{D}_1$ and let $t_1,t_2,t_3\in[0,1]$ be such that $$t_1+t_2\rho^2+t_3(1+2\rho+\rho^2)=\frac{1}{p}(m+n\rho+o\rho^2).$$ This gives rise to the equalities \begin{equation}\label{eq:paramti}
    \begin{split}
        t_1+t_3&=\frac{1}{p}m, \\
        2t_3&=\frac{1}{p}n, \\
        t_2+t_3&=\frac{1}{p}o.
    \end{split}
\end{equation} We treat this as a system of equations on $t_1$, $t_2$ and $t_3$. The second equation gives that $t_3=\frac{n}{2p}$ with $0\leq n\leq 2p$. Carrying this to the first equation, $t_1=\frac{2m-n}{2p}$, with $\frac{n}{2}\leq m\leq\frac{n}{2}+p$. As for the third one, $t_2=\frac{2o-n}{2p}$, with $\frac{n}{2}\leq o\leq\frac{n}{2}+p$.
\end{proof}

\begin{rmk}\normalfont So far, we have not used that $p$ is a prime number, so the analogue conclusion may be reached for a simplest cubic field $K=\mathbb{Q}(\rho)$ and $\delta\coloneqq\mathrm{ind}(\rho)$ instead of $p$.
\end{rmk}

Let us determine which of the points at Lemma \ref{lem:lattice1stparall} are algebraic integers. Let $\{g_1,g_2,g_3\}$ be the integral basis $B_p(k,l)$ of $K$ from Proposition \ref{pro:charactintbasis}. For $0\leq n\leq2p$ and $\frac{n}{2}\leq m,o\leq\frac{n}{2}+p$, we have that $$\frac{m+n\rho+o\rho^2}{p}=\frac{m-ko}{p}g_1+\frac{n-lo}{p}g_2+og_3.$$ This is an algebraic integer if and only if $m\equiv ko\,(\mathrm{mod}\,p)$ and $n\equiv lo\,(\mathrm{mod}\,p)$. 

\begin{pro}\label{pro:firstparalgen} Let $p\geq3$ be a prime and let $K=\mathbb{Q}(\rho)$ be a simplest cubic field with $\mathrm{ind}(\rho)=p$. Then $$\mathcal{D}_1\cap\mathcal{O}_K=\Big\{\frac{m+n\rho+o\rho^2}{p}\,\mid0\leq n\leq 2p,\,\frac{n}{2}\leq m,o\leq\frac{n}{2}+p,\,m\equiv ko\,(\mathrm{mod}\,p),\,n\equiv lo\,(\mathrm{mod}\,p)\Big\}.$$
\end{pro}

Let us check under which conditions the integers $\frac{n}{2}\leq m,o\leq\frac{n}{2}+p$ are uniquely determined by $n$. The interval $[\frac{n}{2},\frac{n}{2}+p]$ has length $p$, so non-uniqueness implies that either of $m$ and $o$ lies in the extremes. If $2m\equiv n\,(\mathrm{mod}\,p)$, then the congruences $m\equiv ko\,(\mathrm{mod}\,p)$ and $n\equiv lo\,(\mathrm{mod}\,p)$ yield $2ko\equiv lo\,(\mathrm{mod}\,p)$. Equivalently, $(l-2k)o\equiv0\,(\mathrm{mod}\,p)$. Recall from Proposition \ref{pro:l-2k} that $l\equiv 2k+2\,(\mathrm{mod}\,p)$, so $o\equiv0\,(\mathrm{mod}\,p)$, and then, $m\equiv0\,(\mathrm{mod}\,p)$. If $2o\equiv n\,(\mathrm{mod}\,p)$, we have $(l-2)o\equiv0\,(\mathrm{mod}\,p)$, reaching the same conclusion as before. In both cases, we also deduce that $p$ divides $n$, so $n\in\{0,p,2p\}$. Let us analyze what happens at each case.
\begin{itemize}
    \item If $n=0$, then $0\leq m,o\leq p$ with $m,o\equiv0\,(\mathrm{mod}\,p)$, so $m,o\in\{0,p\}$. We get $\alpha\in\{0,1,\rho^2,1+\rho^2\}$.
    \item If $n=p$, then $\frac{p}{2}\leq m,o\leq\frac{3p}{2}$ with $m,o\equiv0\,(\mathrm{mod}\,p)$, so $m=o=p$, and we get $\alpha=1+\rho+\rho^2$.
    \item If $n=2p$, similarly $m,o\in\{p,2p\}$, and we obtain $\alpha\in\{(\rho'')^{-2},1+(\rho'')^{-2},\rho^2+(\rho'')^{-2},1+\rho^2+(\rho'')^{-2}\}$.
\end{itemize}

We see that $m$ and $o$ are uniquely determined if and only if $n\neq0,2p$. For all these cases, we shall write $\alpha(n)$ for the element of $\mathcal{D}_1\cap\mathcal{O}_K$ determined by $n$ as in Proposition \ref{pro:firstparalgen}. On the other hand, the non-zero elements arising from the cases $n=0,2p$ are either totally positive units, which are indecomposables equivalent to $1$, or sums of totally positive units, which are decomposables. Thus, we are often not interested in these cases. This leads us to define $$\mathcal{D}_1^*=\{t_1+t_2\rho^2+t_3(\rho'')^{-2}\,\mid\,\,0<t_1,t_2,t_3<1\}.$$ Our previous argument proves that for each $0\leq n\leq 2p$, $n\neq0,2p$ implies that $\alpha(n)\in\mathcal{D}_1^*$. Actually, the converse holds.

\begin{pro}\label{pro:notanedge} Let $\alpha=\frac{m+n\rho+o\rho^2}{p}\in\mathcal{D}_1$ with $m,n,o\in\mathbb{Z}$ as in Proposition \ref{pro:firstparalgen}. Then $\alpha\in\mathcal{D}_1^*$ if and only if $1\leq n\leq 2p-1$.
\end{pro}
\begin{proof}
Let $0\leq t_1,t_2,t_3\leq1$ be such that $\alpha=t_1+t_2\rho^2+t_3(\rho'')^{-2}$. It is enough to prove that if $n\neq0,2p$ then $0<t_1,t_2,t_3<1$. It is immediate that $n\neq 0,2p$ implies $0<t_3<1$.

Let us assume that $t_2=0$ (resp. $t_2=1)$. Then $\alpha=t_1+t_3(\rho'')^{-2}$ (resp. $\alpha-\rho^2=t_1+t_3(\rho'')^{-2}$). We have that \begin{equation*}
    \begin{split}
        t_1+t_3(\rho'')^{-2}&=t_1+t_3((1-k)g_1+(2-l)g_2+pg_3)
        \\&=(t_1+(1-k)t_3)g_1+(2-l)t_3g_2+pt_3g_3.
    \end{split}
\end{equation*} We have $t_1+t_3(\rho'')^{-2}=\alpha$ (resp. $\alpha-\rho^2$), which belongs to $\mathcal{O}_K$, so its coordinates with respect to the integral basis are integer numbers. In particular, $(2-l)t_3\in\mathbb{Z}$. From the third equality at \eqref{eq:paramti} we get $t_3=\frac{o}{p}$ (resp. $t_3=\frac{o-p}{p}$). But then $(2-l)t_3=\frac{(2-l)o}{p}$ (resp. $(2-l)t_3=\frac{(2-l)(o-p)}{p}$), which is known to be an integer number. Since $l\equiv 2(k+1)\,(\mathrm{mod}\,p)$ and $k\not\equiv0\,(\mathrm{mod}\,p)$, we have that $p\nmid 2-l$. Necessarily $p\mid o$ (resp. $p\mid o-p$). Hence, $t_3\in\mathbb{Z}$, so $n\in\{0,2p\}$, which is against our assumption.

Next, we assume that $t_1=0$ (resp. $t_1=1$). Then $\alpha=t_2\rho^2+t_3(\rho'')^{-2}$ (resp. $\alpha-1=t_2\rho^2+t_3(\rho'')^{-2}$). We have that \begin{equation*}
    \begin{split}
        t_2\rho^2+t_3(\rho'')^{-2}&=t_2(-kg_1-lg_2+pg_3)+t_3((1-k)g_1+(2-l)g_2+pg_3)
        \\&=(-kt_2+(1-k)t_3)g_1+(-lt_2+(2-l)t_3)g_2+p(t_2+t_3)g_3.
    \end{split}
\end{equation*} We have that $t_2\rho^2+t_3(\rho'')^{-2}=\alpha$ (resp. $\alpha-1$, which belongs to $\mathcal{O}_K$, so we can argue as in the previous case. For convenience, we call $r=o-m$ and $s=m$ (resp. $r=o-m+p$ and $s=m-p$), so that $t_2=\frac{r}{p}$ and $t_3=\frac{s}{p}$. We get the congruences $$\begin{cases}
    -kr+(1-k)s\equiv0\,(\mathrm{mod}\,p), \\
    -lr+(2-l)s\equiv0\,(\mathrm{mod}\,p).
\end{cases}$$ We treat them as an homogeneous system on $r$ and $s$, and then the determinant of the coefficient matrix is $$\begin{vmatrix}
    -k & 1-k \\
    -l & 2-l
\end{vmatrix}=-k(2-l)+l(1-k)=-2k+lk+l-lk=l-2k\equiv2\,(\mathrm{mod}\,p).$$ Therefore, $r\equiv s\equiv0\,(\mathrm{mod}\,p)$. In particular, $p\mid m$ (resp. $p\mid m-p$) and hence $t_3\in\mathbb{Z}$, which again contradicts our assumption.
\end{proof}

We summarize what we have done in this section so far. We want to identify the indecomposables of $K$ up to multiplication with totally positive units that lie at $\mathcal{D}_1$. We have characterized the points of $\mathcal{D}_1$ that lie at the intersection $\mathcal{D}_1\cap\mathcal{O}_K$ in terms of three parameters $m,n,o\in\mathbb{Z}$, $m,o$ being dependent on $n$. We have also described the points corresponding to sums of edges of $\mathcal{D}_1$ (for which $t_i\in\{0,1\}$), which are not candidates to indecompsability, as they are either equivalent to $1$ or decomposables. We have defined $\mathcal{D}_1^*$ as the set obtained by removing these sums of edges from $\mathcal{D}_1$ and characterize their points in terms of $n$. Finally, we state the points of $\mathcal{D}_1$ that are candidates to indecomposability.

\begin{coro}\label{coro:cand1stparall} Let $p>3$ be a prime and let $K=\mathbb{Q}(\rho)$ be a simplest cubic field with $\mathrm{ind}(\rho)=p$. The indecomposables of $K$ at $\mathcal{D}_1$ other than the three edges lie, up to multiplication by totally positive units, in \begin{equation}\label{eq:cand1stparall}
    \mathcal{D}_1^*\cap\mathcal{O}_K=\Big\{\frac{m+n\rho+o\rho^2}{p}\,\mid1\leq n\leq 2p-1,\,\frac{n}{2}\leq m,o\leq\frac{n}{2}+p,\,m\equiv ko\,(\mathrm{mod}\,p),\,n\equiv lo\,(\mathrm{mod}\,p)\Big\}.
\end{equation} Moreover, for each element $\frac{m+n\rho+o\rho^2}{p}$ at this intersection, $m$ and $o$ are uniquely determined by $n$. Consequently, we denote $\alpha(n)\coloneqq\frac{m+n\rho+o\rho^2}{p}$.
\end{coro}

\subsection{Minimal trace for elements in the first parallelepiped}

Write $B_p(k,l)=\{g_1,g_2,g_3\}$ and let $\{\varphi_1,\varphi_2,\varphi_3\}$ be its trace-dual basis. That is, $\varphi_1,\varphi_2,\varphi_3\in K$ and $\mathrm{Tr}(\varphi_ig_j)=\delta_{ij}$ for all $1\leq i,j\leq 3$. We see that $\varphi_i\in\mathcal{O}_K^{\vee}$ for all $i\in\{1,2,3\}$ and in fact they form a $\mathbb{Z}$-basis of $\mathcal{O}_K^{\vee}$. The coordinates of the elements $\varphi_i$ with respect to $B_p(k,l)$ can be found at \cite[Section 4]{giltinkova2024}.

Recall that the minimal trace of an element $\alpha\in\mathcal{O}_K^+$ is the quantity $\mathrm{min}_{\delta\in\mathcal{O}_K^{\vee,+}}\mathrm{Tr}(\delta\alpha)$, and that elements with minimal trace one are indecomposables. We identify a distinguished element $\gamma\in\mathcal{O}_K^{\vee,+}$, for which we will eventually prove that it realizes the minimal trace.

\begin{pro}\label{pro:elemcodiffl} The element $$\gamma\coloneqq\frac{a^2+4a+12+2a\rho-3\rho^2}{\Delta}$$ is totally positive. Moreover.
\begin{enumerate}[label=\arabic*)]
    \item If $l=2k+2$, then $\gamma=2\varphi_1-\varphi_2$.
    \item If $l=2k+2-p$, then $\gamma=2\varphi_1-\varphi_2+\varphi_3$.
\end{enumerate}
In particular, $\gamma\in\mathcal{O}_K^{\vee,+}$
\end{pro}
\begin{proof}
A straightforward calculation yields $$(1+\rho+\rho^2)(a^2+4a+12+2a\rho-3\rho^2)=\Delta.$$ Equivalently, $\gamma=\frac{1}{1+\rho+\rho^2}$. Now, $1+x+x^2=(x+\frac{1}{2})^2+\frac{3}{4}>0$ for every $x\in\R$, so $\gamma$ is totally positive. Let us prove its two possible descriptions. By duality, we have \begin{equation}\label{eq:exprgamma}
    \gamma=\sum_{i=1}^3\mathrm{Tr}(\gamma g_i)\varphi_i.
\end{equation} Let us compute $\mathrm{Tr}(\gamma g_i)$ for $i\in\{1,2,3\}$. Note that, for each $j\in\mathbb{N}$, $S_j=\mathrm{Tr}(\rho^j)$ is the $j$-th Newton sum for the polynomial $f$. It is trivial that $S_0=3$ and $S_1=a$. We find $S_2$ and $S_3$ using the recurrence relations of Newton sums in terms of the coefficients of $f$:
\begin{equation*}
    \begin{split}
        S_2&=aS_1+2(a+3)=a^2+2a+6,
        \\S_3&=aS_2+(a+3)S_1+3=a^3+3a^2+9a+3.
    \end{split}
\end{equation*}
Now, one has \begin{equation*}
    \begin{split}
        \Delta\mathrm{Tr}(\gamma)&=(a^2+4a+12)\mathrm{Tr}(1)+2a\mathrm{Tr}(\rho)-3\mathrm{Tr}(\rho^2)
        \\&=3(a^2+4a+12)+2a^2-3(a^2+2a+6)
        \\&=3a^2+12a+36+2a^2-3a^2-6a-18
        \\&=2a^2+6a+18=2\Delta.
    \end{split}
\end{equation*} Therefore, $\mathrm{Tr}(\gamma g_1)=\mathrm{Tr}(\gamma)=2$. Next, \begin{equation*}
    \begin{split}
        \Delta\mathrm{Tr}(\gamma\rho)&=(a^2+4a+12)\mathrm{Tr}(\rho)+2a\mathrm{Tr}(\rho^2)-3\mathrm{Tr}(\rho^3)
        \\&=a^3+4a^2+12a+2a^3+4a^2+12a-3a^3-9a^2-27a-9
        \\&=-a^2-3a-9=-\Delta.
    \end{split}
\end{equation*} We find that $\mathrm{Tr}(\gamma g_2)=\mathrm{Tr}(\gamma\rho)=-1$. In order to find $\mathrm{Tr}(\gamma g_3)$, first we calculate $\mathrm{Tr}(\gamma\rho^2)$. To do so, we take traces at the identity $\gamma(1+\rho+\rho^2)=1$, obtaining $$\mathrm{Tr}(\gamma\rho^2)=3-\mathrm{Tr}(\gamma)-\mathrm{Tr}(\gamma\rho)=2.$$ Then, \begin{equation*}
    \begin{split}
        \mathrm{Tr}(\gamma g_3)&=\frac{k\mathrm{Tr}(\gamma)+l\mathrm{Tr}(\gamma\rho)+\mathrm{Tr}(\gamma\rho^2)}{p}
        \\&=\frac{2k-l+2}{p}
        \\&=\begin{cases}
            0 & \hbox{if }l=2k+2 \\
            1 & \hbox{if }l=2k+2-p
        \end{cases}
    \end{split}
\end{equation*} Replacing at \eqref{eq:exprgamma}, the statement follows.
\end{proof}

In order to prove that $\gamma$ achieves the minimal trace for the elements at $\mathcal{D}_1^*\cap\mathcal{O}_K$, first we establish a technical lemma.

\begin{lem}\label{lem:nottwotraces} Given $\delta\in\mathcal{O}_K^{\vee,+}$, we have at most one of the following identities:
$$\mathrm{Tr}(\delta)=1,\quad\mathrm{Tr}(\delta\rho^2)=1,\quad\mathrm{Tr}(\delta(\rho'')^{-2})=1.$$
\end{lem}
\begin{proof}
Call $A=\mathrm{Tr}(\delta)$, $B=\mathrm{Tr}(\delta\rho^2)$ and $C=\mathrm{Tr}(\delta(\rho'')^{-2})$. Let us consider the quadratic form $Q_{\delta}(x)=\mathrm{Tr}(\delta x^2)$, $x\in K$, and its associated bilinear form $\langle x,y\rangle_{\delta}=\mathrm{Tr}(\delta xy)$, that takes integer values if $x,y\in\mathcal{O}_K$. Then $A=Q_{\delta}(1)$, $B=Q_{\delta}(\rho)$ and $C=Q_{\delta}(1+\rho)$. We will prove that two of these numbers being one leads to a contradiction. First, suppose that $A=B=1$. Since $1$ and $\rho$ are linearly independent, by the Cauchy-Schwarz inequality, $$\mid\langle 1,\rho\rangle_{\delta}\mid<\sqrt{Q_{\delta}(1)Q_{\delta}(\rho)}=\sqrt{AB}=1.$$ Thus, $\mathrm{Tr}(\delta\rho)=0$. Now, \begin{equation*}
    \begin{split}
        C&=\mathrm{Tr}(\delta(1+\rho)^2)
        \\&=\mathrm{Tr}(\delta)+\mathrm{Tr}(\delta\rho^2)+2\mathrm{Tr}(\delta\rho)
        \\&=A+B=2.
    \end{split}
\end{equation*} Similarly, since the systems $\{1,1+\rho\}$ and $\{\rho,1+\rho\}$ are also linearly independent, we prove that $A=C=1$ imply $B=2$ and $B=C=1$ imply $A=2$. Therefore, $(A,B,C)\in\{(1,1,2),(1,2,1),(2,1,1)\}$.

Write $\delta=\sum_{i=1}^3a_i\varphi_i$, $a_i\in\mathbb{Z}$. Then $A=a_1$, $B=-ka_1-la_2+pa_3$ and $C=(1-k)a_1+(2-l)a_2+pa_3$. We deduce that $C-B=a_1+2a_2=A+2a_2$, so $a_2=\frac{C-B-A}{2}$. Now, we reduce the equality for $B$ mod $p$, and using that $l\equiv2(k+1)$, we get $$B\equiv-kA-(k+1)(C-B-A)\,(\mathrm{mod}\,p).$$ This simplifies to $$A-C+k(B-C)\equiv0\,(\mathrm{mod}\,p).$$ If $(A,B,C)=(1,1,2)$, we get that $k\equiv-1\,(\mathrm{mod}\,p)$. But then $l\equiv0\,(\mathrm{mod}\,p)$, which is a contradiction. If $(A,B,C)=(1,2,1)$, then $k\equiv0\,(\mathrm{mod}\,p)$, again a contradiction. Finally, $(A,B,C)=(2,1,1)$ yields $1\equiv0\,(\mathrm{mod}\,p)$, also impossible. This concludes the proof.
\end{proof}

\begin{thm}\label{thm:gammamintrace} Let $p>3$ be a prime number and let $K=\mathbb{Q}(\rho)$ be a simplest cubic field with $\mathrm{ind}(\rho)=p$. For every $\alpha\in\mathcal{D}_1^*\cap\mathcal{O}_K$, we have $$\mathrm{min}_{\delta\in\mathcal{O}_K^{\vee,+}}\mathrm{Tr}(\delta\alpha)=\mathrm{Tr}(\gamma\alpha).$$
\end{thm}
\begin{proof}
Let $1\leq n\leq 2p-1$ be such that $\alpha=\alpha(n)$ and let $m,o\in\mathbb{Z}$ be such that $\alpha=\frac{m+n\rho+o\rho^2}{p}$. We proceed by contradiction. Suppose that there is some $\delta\in\mathcal{O}_K^{\vee,+}$ such that $\mathrm{Tr}(\delta\alpha)<\mathrm{Tr}(\gamma\alpha)$. Call $q=\mathrm{Tr}(\gamma\alpha)-\mathrm{Tr}(\delta\alpha)$, so that our assumption is $q\geq1$.

Write $\delta=\sum_{i=1}^3a_i\varphi_i$ and call $A=\mathrm{Tr}(\delta)$, $B=\mathrm{Tr}(\delta\rho^2)$ and $C=\mathrm{Tr}(\delta(\rho'')^{-2})$. We calculate $$\mathrm{Tr}(\gamma\alpha)=t_1\mathrm{Tr}(\gamma)+t_2\mathrm{Tr}(\gamma\rho^2)+t_3\mathrm{Tr}(\gamma(\rho'')^{-2})=2(t_1+t_2+t_3),$$ $$\mathrm{Tr}(\delta\alpha)=t_1A+t_2B+t_3C.$$ Then $$q=(2-A)t_1+(2-B)t_2+(2-C)t_3.$$ If $A,B,C\geq2$, we would get $q\leq0$, which is a contradiction. Therefore, at least one of $A$, $B$ and $C$ coincides with $1$. By  Lemma \ref{lem:nottwotraces}, we see that this happens for exactly one of them. Therefore, $$0<q\leq\mathrm{max}(t_1,t_2,t_3)<1,$$ the last inequality coming from Proposition \ref{pro:notanedge}. This contradicts that $q\in\N$, concluding the proof.
\end{proof}

\subsection{Indecomposables have minimal trace one}

It is known that the elements of $\mathcal{O}_K$ with minimal trace one are indecomposable, but the converse does not hold in general. In this section, we shall prove that in $\mathcal{D}_1$ the converse holds. That is, the indecomposables of $K$ in $\mathcal{D}_1$ are exactly the elements therein with minimal trace one.

The strategy is to translate the problem to the $\mathbb{Z}$-lattice $\mathbb{Z}^3$. Let us consider the map $$\begin{array}{rccl}
    \beta\colon & \mathbb{Z}^3 & \longrightarrow & K, \\
     & (b_1,b_2,b_3) & \longmapsto & \frac{b_1+b_2\rho^2+b_3(\rho'')^{-2}}{2p}.
\end{array}$$ It is immediate that $\beta$ is a homomorphism of $\mathbb{Z}$-modules. Moreover, if $\alpha=\frac{m+n\rho+o\rho^2}{p}\in\mathcal{D}_1^*\cap\mathcal{O}_K$, then $\beta(2m-n,2o-n,n)=\alpha$.

Since $1\leq k\leq p-1$, it makes sense to consider the odd lift $k^{\circ}$ of $k$ modulo $2p$, defined as $k^{\circ}=k$ if $k$ is odd and $k^{\circ}=k+p$ if $k$ is even.

\begin{defi}\label{def:centtr1triple} We say that a point $B=(b_1,b_2,b_3)\in\mathbb{Z}^3$ is a centered trace-one triple if:
\begin{enumerate}[label=\arabic*)]
    \item\label{def:centtr1triple1} $b_1\equiv k^{\circ}b_3\,(\mathrm{mod}\,2p)$, $b_2\equiv(k^{\circ})^2b_3\,(\mathrm{mod}\,2p)$.
    \item\label{def:centtr1triple2} $-p<b_1,b_2,b_3<p$ and $b_1+b_2+b_3=p$.
\end{enumerate}
\end{defi}

\begin{lem}\label{lem:p<a} If $K=\mathbb{Q}(\rho)$ is a non-monogenic simplest cubic field with $\mathrm{ind}(\rho)=p$, then $p<a$.
\end{lem}
\begin{proof}
By Lemma \ref{lem:sqdivdiscr}, $p^2\mid\Delta$. Write $\Delta=\Delta'p^2$ for $\Delta'\in\mathbb{Z}$. If $\Delta'=1$, then $\Delta=p^2$ and \begin{equation*}
    \begin{split}
        (2p-(2a+3))(2p+2a+3)&=4p^2-(2a+3)^2
        \\&=4p^2-4a^2-12a-9
        \\&=4p^2-4\Delta+27
        \\&=27
    \end{split}
\end{equation*} Then, $\{2p-(2a+3),2p+2a+3\}=\{1,27\}$ or $\{3,9\}$. The first possibility leads to $p=7$ and $a=5$, while the second one yields $p=3$ and $a=0$. Both of these contradict that $a\geq 41$. Then $p^2\leq\frac{\Delta}{2}<a^2$, whence $p<a$ follows.
\end{proof}

\begin{pro}\label{pro:centertripposit} If $B\in\mathbb{Z}^3$ is a centered trace-one triple, then $\beta(B)\in\mathcal{O}_K^+$ and $\mathrm{Tr}(\gamma\beta(B))=1$.
\end{pro}
\begin{proof}
Write $B=(b_1,b_2,b_3)$. Then $\beta(B)=t_1+t_2\rho^2+t_3(\rho'')^{-2}$ with $t_i=\frac{b_i}{2p}$, $1\leq i\leq 3$. Using that $(\rho'')^{-2}=1+2\rho+\rho^2$, we rewrite $\beta(B)=\frac{m+n\rho+o\rho^2}{p}$ with $$m=\frac{b_1+b_3}{2},\quad n=b_3,\quad o=\frac{b_2+b_3}{2}.$$ Note that the conditions at \ref{def:centtr1triple1} imply that $b_1,b_2,b_3$ have the same parity, and the equality $b_1+b_2+b_3=p$ yields that all of them are odd. In particular, $m,o\in\mathbb{Z}$. Note that $m=\frac{p-b_2}{2}\geq1$ and $o=\frac{p-b_1}{2}\geq 1$, while $-p<n<p$; equivalently, $\mid n\mid<p$.

First, we check that $\beta(B)\in\mathcal{O}_K$. We have $\beta(B)=\sum_{i=1}^3\beta_ig_i$ with $\beta_1=\frac{m-ko}{p}$, $\beta_2=\frac{n-lo}{p}$ and $\beta_3=o$. We already know that $\beta_3\in\mathbb{Z}$. We now check the integrality of $\beta_1$. We have \begin{equation*}
    \begin{split}
        2(m-ko)&=b_1+b_3-k(b_2+b_3)
        \\&\equiv-b_2+kb_1\,(\mathrm{mod}\,p).
    \end{split}
\end{equation*} From \ref{def:centtr1triple1} it follows that $b_1\equiv kb_3\,(\mathrm{mod}\,p)$ and $b_2\equiv k^2b_3\,(\mathrm{mod}\,p)$, so $2(m-ko)\equiv0\,(\mathrm{mod}\,p)$, whence $p\mid m-ko$ and $\beta_1\in\mathbb{Z}$ as desired. As for $\beta_2$, \begin{equation*}
    \begin{split}
        n-lo&=b_3-l\frac{b_2+b_3}{2}
        \\&\equiv b_3-(k+1)(b_2+b_3)\,(\mathrm{mod}\,p)
        \\&\equiv b_3-(k+1)(k^2+1)b_3\,(\mathrm{mod}\,p)
        \\&\equiv b_3-k^3b_3\,(\mathrm{mod}\,p)
        \\&\equiv0\,(\mathrm{mod}\,p)
    \end{split}
\end{equation*} because $k^3\equiv1\,(\mathrm{mod}\,p)$. We conclude that $\beta_2\in\mathbb{Z}$.

Next, we check that $\mathrm{Tr}(\gamma\beta(B))=1$. Indeed, $$\mathrm{Tr}(\gamma\beta(B))=2(t_1+t_2+t_3)=\frac{b_1+b_2+b_3}{p}=1.$$

It remains to prove that $\beta(B)$ is totally positive. First, we check that it is positive. If $n>0$ it is immediate (as $\rho$ is positive). Suppose that $n\leq 0$. Then $p\beta(B)=m+\rho(o\rho+n)$ with $$o\rho+n\geq\rho+n>a+1-p>0$$ because of Lemma \ref{lem:p<a}. Next, we check the positivity of $\beta(B)'$. Let us rewrite $\rho'=-1-\eta$ with $\eta=\frac{1}{\rho}$, so $\frac{1}{2a}<\eta<\frac{1}{a}$. We have \begin{equation*}
    \begin{split}
        2p\beta(B)'&=b_1+b_2(\eta^2+2\eta+1)+b_3\eta^2
        \\&=b_1+b_2+2b_2\eta+(b_2+b_3)\eta^2
        \\&=p-b_3+2b_2\eta+(p-b_1)\eta^2.
    \end{split} 
\end{equation*} If $b_2\geq0$, we obtain immediately that $2p\beta(B)'>0$. If $b_2<0$, using that $p-b_3$ is positive and even, $$2p\beta(B)'>2+2b_2\eta>2-\frac{2}{a}p=2\frac{a-p}{a}>0.$$ We move on to $\beta(B)''=\frac{m+n\rho''+o(\rho'')^2}{p}$. If $n\leq 0$, the positivity is immediate since $\rho''$ is negative. If $n>0$, then $$p\beta(B)''=m+n\rho''+o(\rho'')^2>m-\frac{n}{a+2}>1-\frac{p}{a+2}>0,$$ where we have used, once again, Lemma \ref{lem:p<a}. This finishes the proof.
\end{proof}

\begin{lem}\label{lem:congdiff} Let $\alpha=\frac{u+v\rho^2+w(\rho'')^{-2}}{2p}\in\mathcal{D}_1^*\cap\mathcal{O}_K$. Then:
\begin{enumerate}[label=\arabic*)]
    \item\label{lem:congdiff1} $u\equiv k^{\circ}w\,(\mathrm{mod}\,2p)$.
    \item\label{lem:congdiff2} $v\equiv (k^{\circ})^2w\,(\mathrm{mod}\,2p)$.
\end{enumerate}
\end{lem}
\begin{proof}
Write $\alpha=\frac{m+n\rho+o\rho^2}{p}$. Since $n=w$, we have \begin{equation*}
    \begin{split}
        u=2m-w&\equiv2kl^{-1}w-w\,(\mathrm{mod}\,p)
        \\&=(2kl^{-1}-1)w
        \\&=(k(k+1)^{-1}-1)w
        \\&\equiv(-k^2-1)w\,(\mathrm{mod}\,p)
        \\&\equiv kw\,(\mathrm{mod}\,p)
    \end{split}
\end{equation*} Now, $u$ has the same parity as $w$, and $k^{\circ}$ is odd by definition, so $u$ has the same parity as $k^{\circ}w$. Then, \ref{lem:congdiff1} follows. The congruence \ref{lem:congdiff2} is showed similarly.
\end{proof}

\begin{thm}\label{thm:charactmintrace1} An element $\alpha\in\mathcal{D}_1^*\cap\mathcal{O}_K$ is indecomposable if and only if it has minimal trace one.
\end{thm}
\begin{proof}
The implication from right to left is trivial, so it is enough to prove the converse. Write $\alpha=\frac{m+n\rho+o\rho^2}{p}$. Call $u=2m-n$, $v=2o-n$ and $w=n$ and $A=(u,v,w)$, so that $\beta(A)=\alpha$. Let $t_{\gamma}\coloneqq\mathrm{Tr}(\gamma\alpha)$. From Theorem \ref{thm:gammamintrace}, we know that $\alpha$ has minimal trace $t_{\gamma}$. We shall assume that $t_{\gamma}\neq1$. Since $0<u,v,w<2p$, then $t_{\gamma}=\frac{u+v+w}{p}<6$. Thus, we are left with $2\leq t_{\gamma}\leq 5$. In all these cases, we will find $B\in\mathbb{Z}^3$ such that $\beta(B),\beta(A-B)\in\mathcal{O}_K^+$. Since $\beta$ is a $\mathbb{Z}$-linear homomorphism, this will translate into a decomposition of $\alpha$ as a sum of elements in $\mathcal{O}_K^+$, proving its decomposability.

First, suppose that $t_{\gamma}=2$. Then, $u+v+w=2p$ and $u,v,w$ are even. We know from Lemma \ref{lem:congdiff} that $u\equiv k^{\circ}w\,(\mathrm{mod}\,2p)$ and $v\equiv (k^{\circ})^2w\,(\mathrm{mod}\,2p)$. Let us define $$B=(p-v,p-w,p-u),\quad C=A-B=(p-w,p-u,p-v).$$ Let us check that $B$ and $C$ are centered-one triples. We have $$k(p-u)\equiv-ku\equiv-k^2w\equiv-v\equiv p-v\,(\mathrm{mod}\,p).$$ Similarly, $$k^2(p-u)\equiv k(p-v)\equiv p-w\,(\mathrm{mod}\,p).$$ Since the coordinates $p-u$, $p-v$ and $p-w$ are odd, taking lifts modulo $2p$ yield $$p-v\equiv k^{\circ}(p-u)\,(\mathrm{mod}\,2p),\quad p-w\equiv(k^{\circ})^2(p-u)\,(\mathrm{mod}\,2p).$$ Hence, $$k(p-v)\equiv k^2(p-u)\equiv p-w\,(\mathrm{mod}\,p),\quad k^2(p-v)\equiv p-u\,(\mathrm{mod}\,p),$$ and these congruence lift modulo $2p$ to the desired ones. On the other hand, each coordinate of $B$ and $C$ lie in $(-p,p)$, since $0<u,v,w<2p$, and each triple has coordinate sum $3p-(u+v+w)=p$. Thus, both $B$ and $C$ are centered one-triples, and by Proposition \ref{pro:centertripposit}, $\beta(B),\beta(C)\in\mathcal{O}_K^+$.

For the remaining cases, we argue as follows: $\beta(B)\in\mathcal{O}_K^+$ implies that $\beta(A-B)\in\mathcal{O}_K$, and if the coordinates of $A-B$ are non-negative and at least one is positive, then $\beta(A-B)$ is a positive linear combination of edges of $\mathcal{D}_1$, so $\beta(A-B)\in\mathcal{O}_K^+$.

Next, we assume that $t_{\gamma}=3$. In this case we have $u+v+w=3p$. For an integer $x\not\equiv p\,(\mathrm{mod}\,2p)$, define $\widetilde{x}$ as the only integer in $(-p,p)$ that is congruent to $x$ modulo $2p$. Note that some of $u,v,w$ equal $p$ if and only if $u=v=w=p$. Thus, if $A\neq(p,p,p)$, then $u,v,w\neq p$, and we can call $\widetilde{A}=(\widetilde{u},\widetilde{v},\widetilde{w})$. The congruences from Lemma \ref{lem:congdiff} transfer naturally to $\widetilde{u},\widetilde{v},\widetilde{w}$. We consider several subcases.
\begin{itemize}
    \item Suppose that exactly one of $u,v,w$ is greater than $p$. Then, $\widetilde{u}+\widetilde{v}+\widetilde{w}=p$ and $\widetilde{A}$ is a centered trace-one triple, so $\beta(\widetilde{A})\in\mathcal{O}_K^+$. Moreover, $A-\widetilde{A}=(u-\widetilde{u},v-\widetilde{v},w-\widetilde{w})$ has one coordinate equal to $2p$ and the other two equal to $0$. Therefore, $\beta(A-\widetilde{A})\in\{1,\rho^2,(\rho'')^{-2}\}\subset\mathcal{O}_K^+$.
    \item Suppose that two of $u,v,w$ are greater than $p$. Then, $\widetilde{u}+\widetilde{v}+\widetilde{w}=-p$ and $-\widetilde{A}$ is a centered trace-one triple. Now, $A+\widetilde{A}=(u+\widetilde{u},v+\widetilde{v},w+\widetilde{w})$ has strictly positive coordinates: if $x\in\{u,v,w\}$ with $x>p$, then $x+\widetilde{x}=2x-2p>0$, and if $x<p$, then $x+\widetilde{x}=2x>0$, so we are done.
    \item Suppose that $u=v=w=p$, that is, $A=(p,p,p)$. Call $b_1=\widetilde{k^{\circ}}$, $b_2=\widetilde{(k^{\circ})^2}$, $b_3=1$ and $B=(b_1,b_2,b_3)$. The sum $b_1+b_2+b_3$ is divisible by $p$ (because $1+k+k^2\equiv0\,(\mathrm{mod}\,p)$), lies between $-3p$ and $3p$, and is odd (because both $k^{\circ}$ and its square are odd and parity is not affected by the $\widetilde{\cdot}$ operation). Hence, $b_1+b_2+b_3\in\{-p,p\}$. Changing signs if necessary, we can assume that $b_1+b_2+b_3=p$. Moreover, the $b_i$ trivially satisfy the congruences from Definition \ref{def:centtr1triple} \ref{def:centtr1triple1}. We obtain that $B$ is a centered trace-one triple. On the other hand, we have trivially that $p-b_i>0$ for all $i\in\{1,2,3\}$, so $A-B=(p-b_1,p-b_2,p-b_3)$ is mapped to $\mathcal{O}_K^+$. 
\end{itemize}

The next case is $t_{\gamma}=4$. We have that $u+v+w=4p$ and $u,v,w$ are even. Now we set $B=(b_1,b_2,b_3)$ with $b_1=u-p$, $b_2=v-p$ and $b_3=w-p$. Then $-p<b_i<p$ for all $1\leq i\leq3$ and $b_1+b_2+b_3=p$. Now, using Lemma \ref{lem:congdiff}, $$kb_3\equiv kw\equiv u\equiv b_1\,(\mathrm{mod}\,p),$$ $$k^2b_3\equiv k^2w\equiv v\equiv b_2\,(\mathrm{mod}\,p).$$ Since $b_1$, $b_2$ and $b_3$ are odd, the congruences lift modulo $2p$ using $k^{\circ}$, so $B$ is a centered trace-one triple. Moreover, $A-B=(p,p,p)$, so $\beta(A-B)=\frac{1+\rho^2+(\rho'')^{-2}}{2}=1+\rho+\rho^2\in\mathcal{O}_K^+$.

Finally, we assume that $t_{\gamma}=5$. We have now that $u+v+w=5p$, and since $1\leq u,v,w\leq 2p-1$, necessarily $u,v,w>p$. Define $B=(b_1,b_2,b_3)$ with $b_1=2p-u$, $b_2=2p-v$ and $b_3=2p-w$. Then $0<b_1,b_2,b_3<p$ and $b_1+b_2+b_3=p$. Since $B\equiv-A\,(\mathrm{mod}\,2p)$ (at each coordinate), the congruences from Definition \ref{def:centtr1triple} \ref{def:centtr1triple1} are satisfied, so $B$ is a centered-one triple. Moreover, $A-B=(2u-2p,2v-2p,2w-2p)$. All the coordinates of $A-B$ are strictly positive, so $\beta(A-B)\in\mathcal{O}_K^+$. This concludes the proof.
\end{proof}

\subsection{A description for indecomposables}

In this section we investigate the structure of indecomposables at $\mathcal{D}_1$. We shall make use of the fact that they correspond to the points for which $\mathrm{Tr}(\gamma\alpha)=1$.

\begin{pro}\label{pro:charactintfract} Let $p>3$ be a prime and let $K=\mathbb{Q}(\rho)$ be a non-monogenic simplest cubic field with integral basis $B_p(k,l)$, $0\leq k,l\leq p-1$. Let $1\leq n\leq 2p-1$. The following statements are equivalent:
\begin{enumerate}[label=\arabic*)]
    \item\label{pro:charactintfract1} $\alpha(n)$ is indecomposable.
    \item\label{pro:charactintfract2} $\Big\lfloor\frac{k^{\circ}n}{2p}\Big\rfloor+\Big\lfloor\frac{\overline{k}^{\circ}n}{2p}\Big\rfloor=\frac{(1+2\varepsilon)n-1}{2}$.
    \item\label{pro:charactintfract3} $\widehat{\frac{k^{\circ}n}{2p}}+\widehat{\frac{\overline{k}^{\circ}n}{2p}}=\frac{p-n}{2p}$.
\end{enumerate}
\end{pro}
\begin{proof}

First, we see the equivalence between \ref{pro:charactintfract1} and \ref{pro:charactintfract2}. We know from Theorem \ref{thm:charactmintrace1} that \ref{pro:charactintfract1} holds if and only if $\mathrm{Tr}(\gamma\alpha)=1$. Recall that for $u=2m-n$, $v=2o-n$ and $w=n$ we have $\mathrm{Tr}(\gamma\alpha(n))=\frac{u+v+w}{p}$, so \ref{pro:charactintfract1} is equivalent to $u+v+w=p$. On the other hand, from Lemma \ref{lem:congdiff} we have $u=[k^{\circ}n]_{2p}$ and $v=[\overline{k}^{\circ}n]_{2p}$. Now, \begin{equation*}
    \begin{split}
        p=u+v+w&=k^{\circ}n-2p\Big\lfloor\frac{k^{\circ}n}{2p}\Big\rfloor+\overline{k}^{\circ}n-2p\Big\lfloor\frac{\overline{k}^{\circ}n}{2p}\Big\rfloor+n
        \\&=(k^{\circ}+\overline{k}^{\circ}+1)n-2p\Big(\Big\lfloor\frac{k^{\circ}n}{2p}\Big\rfloor+\Big\lfloor\frac{\overline{k}^{\circ}n}{2p}\Big\rfloor\Big).
    \end{split}
\end{equation*} Now, we have that $k^{\circ}+\overline{k}^{\circ}+1=k+\overline{k}+2\varepsilon p+1=(1+2\varepsilon)p$, so $$1+2\Big(\Big\lfloor\frac{k^{\circ}n}{2p}\Big\rfloor+\Big\lfloor\frac{\overline{k}^{\circ}n}{2p}\Big\rfloor\Big)=(1+2\varepsilon)n.$$ This is clearly equivalent to \ref{pro:charactintfract2}.

Next, let us check that \ref{pro:charactintfract2} and \ref{pro:charactintfract3} are equivalent. We have \begin{equation*}
    \begin{split}
        \Big\lfloor\frac{k^{\circ}n}{2p}\Big\rfloor+\Big\lfloor\frac{\overline{k}^{\circ}n}{2p}\Big\rfloor&=\frac{k^{\circ}n}{2p}-\widehat{\frac{k^{\circ}n}{2p}}+\frac{\overline{k}^{\circ}n}{2p}-\widehat{\frac{\overline{k}^{\circ}n}{2p}}\\&=\frac{(p-1+2\varepsilon p)n}{2p}-\Big(\widehat{\frac{k^{\circ}n}{2p}}+\widehat{\frac{\overline{k}^{\circ}n}{2p}}\Big).
    \end{split}
\end{equation*} Then \ref{pro:charactintbasis2} holds if and only if \begin{equation*}
    \begin{split}
        \widehat{\frac{k^{\circ}n}{2p}}+\widehat{\frac{\overline{k}^{\circ}n}{2p}}&=\frac{(p-1+2\varepsilon p)n}{2p}-\frac{(1+2\varepsilon)n-1}{2}
        \\&=\frac{(p-1+2\varepsilon p-p-2\varepsilon p)n+p}{2p}
        \\&=\frac{p-n}{2p}.
    \end{split}
\end{equation*}
\end{proof}

\begin{coro}\label{coro:traitindec} Let $1\leq n\leq 2p-1$. If $\alpha(n)$ is indecomposable, then $n$ is odd and $n\leq p-4$.
\end{coro}
\begin{proof}
From Proposition \ref{pro:charactintfract} \ref{pro:charactintfract2} it follows that $n$ is odd and $n\leq p$. But the case $n=p$ would imply $\widehat{\frac{k^{\circ}n}{2p}}=\widehat{\frac{\overline{k}^{\circ}n}{2p}}=0$, and from Lemma \ref{lem:congdiff} it would follow $u\equiv v\equiv 0\,(\mathrm{mod}\,2p)$, which contradicts that $\alpha(n)\in\mathcal{D}_1^*$. Also, if $n=p-2$, then $\widehat{\frac{k^{\circ}n}{2p}}+\widehat{\frac{\overline{k}^{\circ}n}{2p}}=\frac{1}{p}$, and necessarily $\widehat{\frac{k^{\circ}n}{2p}}=\widehat{\frac{\overline{k}^{\circ}n}{2p}}=\frac{1}{2p}$. In particular $k^{\circ}n\equiv\overline{k}^{\circ}n\,(\mathrm{mod}\,2p)$. Since $n$ is odd, it is coprime with $2p$, so $k^{\circ}\equiv\overline{k}^{\circ}\,(\mathrm{mod}\,2p)$. It follows that $k=\overline{k}$, which is a contradiction. We conclude that $n\leq p-4$.
\end{proof}

Let us introduce the following transformation: $$\begin{array}{rccl}
    T \colon & K & \longrightarrow & K, \\
     & \alpha & \longrightarrow & \alpha''(\rho'')^{-2}.
\end{array}$$ It is immediate that $T$ is a $\mathbb{Q}$-linear transformation of the additive group of $K$, but it is not a field automorphism since $T(1)=(\rho'')^{-2}\neq1$. 

For every $\alpha\in K$, we have $$T^2(\alpha)=T(\alpha''(\rho'')^{-2}))=\alpha'(\rho')^{-2}(\rho''^{-2})=\alpha'\rho^2,$$ $$T^3(\alpha)=T(\alpha'\rho^2)=\alpha(\rho'')^2(\rho'')^{-2}=\alpha.$$ Thus $T^3=\mathrm{Id}$, so $T$ is bijective with inverse $T^2$. It is also trivial that $T$ restricts to the ring of integers $\mathcal{O}_K$. Let us see that it also restricts to the totally positive integers. Given $\alpha\in\mathcal{O}_K^+$, we have by definition that $\alpha,\alpha',\alpha''>0$. Then $T(\alpha)=\alpha''(\rho'')^{-2}>0$ and $T^2(\alpha)=\alpha'\rho^2>0$. What is more, the indecomposability of totally positive integers is preserved by $T$. This is immediate from the definition of $T$: given $\alpha\in\mathcal{O}_K$, $T(\alpha)$ is obtained from an application of a Galois automorphism followed by a multiplication of a totally positive unit, and both operations preserve indecomposability. Together with the invertibility of $T$, we obtain the following result.

\begin{pro}\label{pro:indecgroup3} Let $\alpha$ be a totally positive integer of $K$. Then $\alpha$ is indecomposable if and only if so are $T(\alpha)$ and $T^2(\alpha)$.
\end{pro}

Now, $T$ also restricts to $\mathcal{D}_1$. Indeed, given $\alpha=t_1+t_2\rho^2+t_3(\rho'')^{-2}\in\mathcal{D}_1$ with $t_i\in[0,1]$, we have that \begin{equation}
    \begin{split}
        T(\alpha)=\alpha''(\rho'')^{-2}&=(t_1+t_2(\rho'')^2+t_3(\rho')^{-2})(\rho'')^{-2}
        \\&=t_2+t_3\rho^2+t_1(\rho'')^{-2}\in\mathcal{D}_1.
    \end{split}
\end{equation} 
More concretely, we see that $T$ acts on elements at $\mathcal{D}_1^*$ by permuting its coordinates one step to the left side with respect to the edges $(1,\rho^2,(\rho'')^{-2})$. Then a point $\alpha\in\mathcal{D}_1^*$ is fixed by $T$ precisely when $t_1=t_2=t_3$. If it also belongs to $\mathcal{O}_K$, then $u=v=w$, and by Lemma \ref{lem:congdiff}, $(k-1)w\equiv0\,(\mathrm{mod}\,p)$. Since $k\not\equiv1\,(\mathrm{mod}\,p)$ and $0<w<2p$, we get $w=p$. Hence $\alpha=1+\rho+\rho^2$ is the only fixed point of $T$ inside $\mathcal{D}_1^*\cap\mathcal{O}_K$.

\begin{lem}\label{lem:dec111} Let $p>3$ be a prime and let $K=\mathbb{Q}(\rho)$ be a non-monogenic simplest cubic field with $\mathrm{ind}(\rho)=p$. Then $1+\rho+\rho^2$ has minimal trace $3$ and is decomposable.
\end{lem}
\begin{proof}
Call $\alpha=1+\rho+\rho^2$. By Theorem \ref{thm:gammamintrace}, the minimal trace of $\alpha$ is its trace against $\gamma$. But we have $m=n=o=p$, so $$\mathrm{Tr}(\gamma(1+\rho+\rho^2))=\frac{2(m+o)-n}{p}=\frac{4p-p}{p}=3.$$ The decomposability of $1+\rho+\rho^2$ now follows from Theorem \ref{thm:charactmintrace1}.
\end{proof}

Lemma \ref{lem:dec111} together with the fact that $T$ leaves $\mathcal{D}_1^*\cap\mathcal{O}_K$ invariant yields the following consequence.

\begin{coro}\label{coro:numberindec} The number of indecomposables at $\mathcal{D}_1^*$ is divisible by $3$.
\end{coro}

Thus, we can distribute the indecomposables at $\mathcal{D}_1^*$ in subsets of three elements. By Proposition \ref{pro:indecgroup3}, $T$ permutes the elements at each subset. Accordingly, we refer to such subsets at \textit{orbits of indecomposables}. In the following result, we show that the sum of the elements at each orbit is $1+\rho+\rho^2$.

\begin{lem} Given $\alpha\in\mathcal{D}_1^*\cap\mathcal{O}_K$, we have $$\alpha+T(\alpha)+T^2(\alpha)=\mathrm{Tr}(\gamma\alpha)(1+\rho+\rho^2).$$ In particular, $\alpha$ is indecomposable if and only if $\alpha+T(\alpha)+T^2(\alpha)=1+\rho+\rho^2$.
\end{lem}
\begin{proof}
Since $T$ permutes the coordinates $t_1,t_2,t_3$ of elements at $\mathcal{D}_1$ with respect to $(1,\rho^2,(\rho'')^{-2})$, we have that $$\alpha+T(\alpha)+T^2(\alpha)=2(t_1+t_2+t_3)(1+\rho+\rho^2)=\mathrm{Tr}(\gamma\alpha)(1+\rho+\rho^2).$$
\end{proof}

Now, we are able to provide another characterization for indecomposability.

\begin{thm}\label{thm:charactindecorbit} Given $1\leq n\leq 2p-1$, $\alpha(n)$ is indecomposable if and only if $n\leq p-4$ and $n$, $[kn]_p$ and $[k^2n]_p$ are odd.
\end{thm}
\begin{proof}
Suppose that $\alpha\coloneqq\alpha(n)$ is indecomposable. We already know from Corollary \ref{coro:traitindec} that $n$ is odd and $n\leq p-4$. Thus, $u=2m-n$ and $v=2o-n$ are also odd. Now, it is checked that $$T(\alpha)=\frac{m+o-n+u\rho+m\rho^2}{p},\quad T^2(\alpha)=\frac{o+v\rho+(m+o-n)\rho^2}{p}.$$ By Proposition \ref{pro:indecgroup3}, $T(\alpha)$ and $T^2(\alpha)$ are indecomposables, both belonging to $D_1^*\cap\mathcal{O}_K$. Applying Corollary \ref{coro:traitindec} to them, we get that $u,v\leq p-4$. By Lemma \ref{lem:congdiff}, $u=[kn]_p$ and $v=[k^2n]_p$, which are odd as desired.

Conversely, suppose that $n\leq p-4$ and that $n$, $[kn]_p$ and $[k^2n]_p$ are odd. Since $1+k+k^2\equiv0\,(\mathrm{mod}\,p)$, $p\mid n+[kn]_p+[k^2n]_p$. In addition, $0<n+[kn]_p+[k^2n]_p<3p$. The sum is odd, so necessarily $n+[kn]_p+[k^2n]_p=p$. Equivalently, $[kn]_p+[k^2n]_p=p-n$. Now, by hypothesis, $[kn]_p$ and $[k^2n]_p=[\overline{k}n]_p$ are odd, so they coincide with their lifts modulo $2p$, which are $[k^{\circ}n]_{2p}$ and $[\overline{k}^{\circ}n]_{2p}$ respectively. We get that $[k^{\circ}n]_{2p}+[\overline{k}^{\circ}n]_{2p}=p-n$, which is equivalent to Proposition \ref{pro:charactintfract} \ref{pro:charactintfract3}. Hence, $\alpha$ is indecomposable.
\end{proof}

Let $\alpha\in\mathcal{D}_1^*\cap\mathcal{O}_K$ be an indecomposable with the usual notation, so that $\alpha=\frac{u+v\rho^2+w(\rho'')^{-2}}{2p}$. We know from Theorem \ref{thm:charactindecorbit} that $w=n\leq p-4$, and from the proof of the theorem it also follows that $u=[kn]_p<p$ and $v=[k^2n]_p<p$. Then $\alpha=\beta(B)$, where $B=(u,v,w)$. From Theorems \ref{thm:gammamintrace} and \ref{thm:charactmintrace1} we have $\mathrm{Tr}(\gamma\alpha)=1$, which in this case becomes $u+v+w=p$. Therefore, $B$ is a centered trace-one triple. Thus, we have proved a converse of Proposition \ref{pro:centertripposit} for elements of $\mathcal{D}_1^*$. As a consequence, we have another characterization for indecomposability at $D_1^*$.

\begin{coro}\label{coro:charactcenttrace1} Let $\alpha=\frac{u+v\rho^2+w(\rho'')^{-2}}{2p}\in\mathcal{D}_1^*\cap\mathcal{O}_K$. Then $\alpha$ is indecomposable if and only if $(u,v,w)$ is a centered trace-one triple.
\end{coro}

\subsection{Explicit results and examples}

In this part, we shall apply the results collected throughout this section so as to derive explicit descriptions of indecomposables. We start with a significant simplification: the indecomposables at the first parallelepiped of a simplest cubic field gather a symmetric description with respect to those at the first parallelepiped of a companion simplest cubic field. 

Let $\overline{K}=\mathbb{Q}(\overline{\rho})$ be a companion simplest cubic field for $K$. Define the map $\Phi\colon K\longrightarrow\overline{K}$ by $$\Phi(1)=\overline{\rho}^2,\quad\Phi(\rho)=\overline{\rho},\quad\Phi(\rho^2)=1$$ and extended $\mathbb{Q}$-linearly. It is immediate that $\Phi$ is a $\mathbb{Q}$-linear isomorphism but not an isomorphism of $\mathbb{Q}$-algebras. 

Write $\overline{\mathcal{D}_1}=\mathcal{D}(1,\overline{\rho}^2,(\overline{\rho}'')^{-2})$ for the first parallelepiped at $\overline{K}$. By linearity, it follows that $\Phi$ sends isomorphically $\mathcal{D}_1$ to $\overline{\mathcal{D}_1}$, and that it restricts to $\mathcal{D}_1^*$.


\begin{lem}\label{lem:symmetry} Given $\alpha=t_1+t_2\rho^2+t_3(\rho'')^{-2}\in\mathcal{D}_1^*$, we have $$\Phi(t_1+t_2\rho^2+t_3(\rho'')^{-2})= t_2+t_1\overline{\rho}^2+t_3(\overline{\rho}'')^{-2},\quad t_1,t_2,t_3\in[0,1].$$
\end{lem}
\begin{proof}
The statement is implied by the equalities $\Phi(1)=\overline{\rho}^2$, $\Phi(\rho^2)=1$ and $\Phi((\rho'')^{-2})=(\overline{\rho}'')^{-2}$. The first two hold by the definition of $\Phi$. As for the third one, since $(\rho'')^{-2}=1+2\rho+\rho^2$, we have $$\Phi((\rho'')^{-2})=\overline{\rho}^2+2\overline{\rho}+1=(\overline{\rho}'')^{-2}.$$
\end{proof}

The map $\Phi$ also preserves algebraic integers at $\mathcal{D}_1^*$.

\begin{lem}\label{lem:algintsym} The equality $\Phi(\mathcal{D}_1^*\cap\mathcal{O}_K)=\overline{\mathcal{D}_1}^*\cap\mathcal{O}_{\overline{K}}$ holds.
\end{lem}
\begin{proof}
Let $\alpha=\alpha(n)\in\mathcal{D}_1^*\cap\mathcal{O}_K$. Since $k\overline{k}\equiv1\,(\mathrm{mod}\,p)$, multiplying by $\overline{k}$ at the congruence $m\equiv ko\,(\mathrm{mod}\,p)$ gives $o\equiv\overline{k}m\,(\mathrm{mod}\,p)$. On the other hand, since $k\overline{l}\equiv l\,(\mathrm{mod}\,p)$, we have $$n\equiv lo\equiv k\overline{l}o\equiv\overline{l}m\,(\mathrm{mod}\,p),$$ proving that $\Phi(\alpha)\in\mathcal{D}_1^*\cap\mathcal{O}_K$.

Thus, we have proved that $$\Phi(\mathcal{D}_1^*\cap\mathcal{O}_K)\subseteq\overline{\mathcal{D}_1}^*\cap\mathcal{O}_{\overline{K}}.$$ Due to the symmetry at the definition of $\Phi$, changing the labels we prove that $$\Phi^{-1}(\overline{\mathcal{D}_1}^*\cap\mathcal{O}_{\overline{K}})\subseteq\mathcal{D}_1^*\cap\mathcal{O}_K.$$ Applying $\Phi$ at both sides of this equality gives the reverse inclusion, and hence the equality.
\end{proof}

What is more, $\Phi$ preserves the minimal trace on $\mathcal{D}_1^*\cap\mathcal{O}_K$.

\begin{coro}\label{coro:indeccomp1stparall} Given $\alpha\in\mathcal{D}_1^*\cap\mathcal{O}_K$, we have $$\mathrm{min}_{\delta\in\mathcal{O}_K^{\vee,+}}\mathrm{Tr}(\delta\alpha)=\mathrm{min}_{\overline{\delta}\in\mathcal{O}_{\overline{K}}^{\vee,+}}\mathrm{Tr}(\overline{\delta}\Phi(\alpha)).$$ In particular, $\alpha$ is an indecomposable of $K$ if and only if $\Phi(\alpha)$ is an indecomposable of $\overline{K}$.
\end{coro}
\begin{proof}
Write $\alpha=\frac{m+n\rho+o\rho^2}{p}$ as in Corollary \ref{coro:cand1stparall}. As already mentioned, $\Phi(\alpha)=\frac{o+n\overline{\rho}+m\overline{\rho}^2}{p}$. Let $$\overline{\gamma}\coloneqq\frac{1}{1+\overline{\rho}+\overline{\rho}^2}.$$ Note that this element is the distinguished element of the codifferent $\mathcal{O}_{\overline{K}}^{\vee}$ from Proposition \ref{pro:elemcodiffl}.

By Theorem \ref{thm:gammamintrace}, we have $$\mathrm{min}_{\delta\in\mathcal{O}_K^{\vee,+}}\mathrm{Tr}(\delta\alpha)=\mathrm{Tr}(\gamma\alpha)=\frac{2(m+o)-n}{p},$$ $$\mathrm{min}_{\overline{\delta}\in\mathcal{O}_{\overline{K}}^{\vee,+}}\mathrm{Tr}(\overline{\delta}\Phi(\alpha))=\mathrm{Tr}(\overline{\gamma}\Phi(\alpha))=\frac{2(o+m)-n}{p}.$$ Thus, both quantities coincide. In particular, one of them equals to $1$ if and only if so does the other one. Then, the last sentence of the statement follows from Theorem \ref{thm:charactmintrace1}.
\end{proof}

Let $\alpha=\beta(u,v,w)\in\mathcal{D}_1^*\cap\mathcal{O}_K$. From Lemma \ref{lem:symmetry}, we have that $\Phi(\alpha)=\beta(v,u,w)$. Combining Corollary \ref{coro:indeccomp1stparall} with Corollary \ref{coro:charactcenttrace1}, we have that $(u,v,w)$ is a centered trace-one triple for $k$ if and only if $(v,u,w)$ is a centered trace-one triple for the companion parameter $\overline{k}$. 

In Table \eqref{tab:famfirstpar}, we show the centered trace-one triples giving indecomposables at $\mathcal{D}_1$ for $7\leq p\leq 103$, so that we broaden the information given at Table \eqref{tab:avalues}. Since we have proved that the ones at a companion simplest cubic field are obtained by exchanging the first two components, we show the results only for one of the two families. We choose the family for which $[a]_{p^2}$ is minimal. Also, we omit the value of $l$, since it is completely determined from $k$.

\begin{table}
\begin{center}
\begin{tabular}{|c|c|c|} \hline
    $p$ & $k$ & Centered trace-one triples \\ \hline 
    $7$ & $2$ & none \\ \hline
    $13$ & $3$ & $(3,9,1)$, $(9,1,3)$, $(1,3,9)$ \\ \hline
    $19$ & $11$ & $(11,7,1)$, $(1,11,7)$, $(7,1,11)$ \\ \hline
    \multirow{2}{*}{$31$} & \multirow{2}{*}{$25$} & $(25,5,1)$, $(1,25,5)$, $(5,1,25)$,\\ 
    & & $(13,15,3)$, $(15,3,13)$, $(3,13,15)$ \\ \hline
    $37$ & $10$ & $(13,19,5)$, $(19,5,13)$, $(5,13,19)$ \\ \hline
    $43$ & $36$ & $(23,11,9)$, $(9,23,11)$, $(11,9,23)$ \\ \hline
    \multirow{3}{*}{$61$} & \multirow{3}{*}{$47$} & $(47,13,1)$, $(1,47,13)$, $(13,1,47)$,\\ 
    & & $(19,39,3)$, $(39,3,19)$, $(3,19,39)$, \\ 
    & & $(29,21,11)$, $(11,29,21)$, $(21,11,29)$ \\ \hline
    \multirow{3}{*}{$67$} & \multirow{3}{*}{$37$} & $(37,29,1)$, $(1,37,29)$, $(29,1,37)$,\\ 
    & & $(51,11,5)$, $(5,51,11)$, $(11,5,51)$, \\ 
    & & $(19,33,15)$, $(33,15,19)$, $(15,19,33)$ \\ \hline
    \multirow{2}{*}{$73$} & \multirow{2}{*}{$64$} & $(47,15,11)$, $(11,47,15)$, $(15,11,47)$,\\ 
    & & $(29,31,13)$, $(31,13,29)$, $(13,29,31)$ \\ \hline
    \multirow{4}{*}{$79$} & \multirow{4}{*}{$55$} & $(55,23,1)$, $(1,55,23)$, $(23,1,55)$, \\
    & & $(7,69,3)$, $(69,3,7)$, $(3,7,69)$, \\
    & & $(21,49,9)$, $(49,9,21)$, $(9,21,49)$, \\
    & & $(35,29,15)$, $(15,35,29)$, $(29,15,35)$ \\ \hline
    \multirow{4}{*}{$97$} & \multirow{4}{*}{$35$} & $(35,61,1)$, $(61,1,35)$, $(1,35,61)$, \\
    & & $(51,39,7)$, $(7,51,39)$, $(39,7,51)$, \\
    & & $(67,17,13)$, $(13,67,17)$, $(17,13,67)$, \\
    & & $(29,45,23)$, $(45,23,29)$, $(23,29,45)$ \\ \hline
    \multirow{4}{*}{$103$} & \multirow{4}{*}{$46$} & $(35,65,3)$, $(65,3,35)$, $(3,35,65)$, \\
    & & $(13,83,7)$, $(83,7,13)$, $(7,13,83)$, \\
    & & $(61,25,17)$, $(17,61,25)$, $(25,17,61)$, \\
    & & $(39,43,21)$, $(43,21,39)$, $(21,39,43)$ \\ \hline
\end{tabular}
\caption{Centered trace-one triples corresponding to indecomposables in $\mathcal{D}_1$ for $7\leq p\leq 103$} \label{tab:famfirstpar}
\end{center}
\end{table}  

The fact that for $p=7$ there are no indecomposables at $\mathcal{D}_1^*$ follows easily: three distinct positive odd residues modulo $7$ sum at least $1+3+5=9>7$, so no triple $(u,v,w)$ can correspond to an indecomposable. 

Using Proposition \ref{pro:charactintfract} \ref{pro:charactintfract2}, we can prove that the element $\alpha(1)$ is indecomposable if and only if $k$ is odd. Indeed, regardless of the parity of $k$, for $n=1$ we have $$\Big\lfloor\frac{k^{\circ}n}{2p}\Big\rfloor+\Big\lfloor\frac{\overline{k}^{\circ}n}{2p}\Big\rfloor=\Big\lfloor\frac{k^{\circ}}{2p}\Big\rfloor+\Big\lfloor\frac{\overline{k}^{\circ}}{2p}\Big\rfloor=0,$$ $$\frac{(1+2\varepsilon)n-1}{2}=\varepsilon$$. Thus, $\alpha(1)$ is indecomposable if and only if $\varepsilon=0$, which by definition occurs if and only if $k$ is odd.

\subsection{Asymptotic behavior of indecomposables}

In this section we do not work anymore with a concrete simplest cubic field with parametric root of prime index $p$. Instead, we write $p$ for a prime number greater than $3$ with $p\equiv1\,(\mathrm{mod}\,3)$, consider the family of simplest cubic fields $K=\mathbb{Q}(\rho)$ with $\mathrm{ind}(\rho)=p$ and analyze the behavior of indecomposables when $p$ increases. For such a simplest cubic field $K$, we write $\mathcal{D}_1(K)$ for the first parallelepiped at $K$.

From Corollary \ref{coro:indeccomp1stparall}, we have that the number of indecomposables at $\mathcal{D}_1(K)$ depends only on $p$. Consequently, let us write $I(p)$ for the number of indecomposables at $\mathcal{D}_1^*(K)$. By Corollary \ref{coro:numberindec}, we have that $$I(p)\equiv0\,(\mathrm{mod}\,3).$$

We shall estimate $I(p)$ based on the property that indecomposables at $\mathcal{D}_1^*$ are of the form $\alpha(n)$ with $1\leq n\leq 2p-1$. In fact, by Theorem \ref{thm:charactindecorbit}, we have that $n\leq p-4$. This leads us to consider $\Omega=\{1,\dots,n-1\}$, endowed with the group action corresponding to multiplication by $k$ mod $p$. The orbits of this action are of the form $$\{n,[kn]_{p},[k^2n]_{p}\},\quad1\leq n\leq p-1.$$ Then, there are $\frac{p-1}{3}$ orbits, and either all or none of their elements are indecomposables, depending on the characterization of indecomposability at the aforementioned theorem. We deduce that $$I(p)=\#\{n\in\{1,\dots,p-1\}\,\mid\,n\leq p-4\hbox{ and }n,[kn]_p\hbox{ and }[k^2n]_p\hbox{ are odd}\}.$$

In practical examples, it is often more convenient to work with the quantity $S(p)=\frac{I(p)}{3}$. We will refer to a system of representatives $\{n_1,\dots,n_{S(p)}\}$ for the orbits giving rise to indecomposables of $K$ as a \textit{system of representatives for indecomposables}.

\subsubsection*{The non-monotonicity of $I(p)$}

There is a pattern for the examples at Table \ref{tab:famfirstpar} that does not hold in general. Namely, if one distribute the simplest cubic fields at the table in two different subfamilies according to the parity of $k$, we see that the number of indecomposables increases with the value of $p$. For greater values of $p$, we can find examples where the monotonicity fails.

\begin{example}\normalfont For the simplest cubic fields with $p=151$, it turns out that $k\in\{32,118\}$, so in this case $k$ is even. A system of representatives for indecomposables is $\{5,7,15,17,25,35\}$, whence $I(151)=18$. Nevertheless, if now we consider the simplest cubic fields with $p=157$, we have that $k\in\{12,144\}$, so again $k$ is even, but in this case a system of representatives for indecomposables is $\{15,17,19,21,43\}$, and $I(157)=15$.

For $k$ odd, we give the following counterexample. For simplest cubic fields with $p=463$, we have that $k\in\{21,441\}$ and a system of representatives for indecomposables is $$\{1,3,5,7,9,11,13,15,17,19,47,49,51,53,55,57,59,93,95,97,99,139\},$$ so $I(463)=66$. On the other hand, for simplest cubic fields with $p=499$, we have that $k\in\{139,359\}$ and a system of representatives for indecomposables is $$\{1,3,9,15,17,23,29,31,37,45,51,53,59,67,73,81,87,95,109,123,145\},$$ whence $I(499)=63$.
\end{example}

\subsubsection*{The asymptotic behavior of $I(p)$}

In this part, we shall prove the formula $$I(p)=\frac{p}{8}+O(\sqrt{p}).$$

Let us consider the set $$\Lambda\coloneqq\{(x,y)\in\mathbb{Z}^2\,\mid\,y\equiv kx\,(\mathrm{mod}\,p)\}.$$ It is easy to see that $\Lambda$ is a free $\mathbb{Z}$-lattice in $\mathbb{R}^2$ with basis $\{(1,k),(0,p)\}$. Write $\lambda_1(\Lambda)$ for the norm of the shortest vector at $\Lambda$.

\begin{lem}\label{lem:shortestnormL} We have $\lambda_1(\Lambda)\geq\sqrt{\frac{2p}{3}}$.
\end{lem}
\begin{proof}
Given $(x,y)\in\Lambda$ non-zero, we have that $$x^2+xy+y^2\equiv x^2(1+k+k^2)\equiv0\,(\mathrm{mod}\,p).$$ On the other hand, $x^2+xy+y^2=(x+\frac{y}{2})^2+\frac{3y^2}{4}>0$. We deduce that $x^2+xy+y^2\geq p$. On the other hand, it is automatic that $x^2+xy+y^2\leq\frac{3}{2}(x^2+y^2)$. All together, we find that $$p\leq\frac{3}{2}(x^2+y^2),$$ whence the inequality at the statement follows.
\end{proof}

Since $\Lambda$ has $\mathbb{Z}$-basis $\{(1,k),(0,p)\}$, its determinant is $$\mathrm{det}(\Lambda)=\begin{vmatrix}
    1 & 0 \\ k & p
\end{vmatrix}=p.$$ Since this is an odd number, reduction mod $2$ projects $\Lambda$ epimorphically to $(\mathbb{Z}/2\mathbb{Z})^2$. Let $$L\coloneqq2\Lambda=\{(x,y)\in\Lambda\,\mid\,x\equiv y\equiv0\,(\mathrm{mod}\,2)\},$$ $$M\coloneqq\{(x,y)\in\Lambda\,\mid\,x\equiv y\equiv1\,(\mathrm{mod}\,2)\}.$$ We will identify indecomposables from the following convex planar set: $$T_p=\{(x,y)\in\mathbb{R}^2\,\mid\,x,y\geq0,\,x+y\leq p\}.$$

\begin{pro}\label{pro:I(p)geom} The number of indecomposables of $K$ at $\mathcal{D}_1^*$ is $$I(p)=\#(M\cap T_p).$$
\end{pro}
\begin{proof}
Let $I(\mathcal{D}_1^*)$ denote the set of indecomposables of $K$ at $\mathcal{D}_1^*$. Recall that for each $\alpha\in I(\mathcal{D}_1^*)$, there is a unique $1\leq n<p$ such that $\alpha=\alpha(n)=\frac{m+n\rho+o\rho^2}{p}$. Consider the map $$\begin{array}{rccl}
    \varphi\colon & I(\mathcal{D}_1^*) & \longrightarrow & \mathbb{Z}^2, \\
     & \alpha(n) & \longrightarrow & (n,[kn]_p).
\end{array}$$ This map is clearly injective. We will prove that $\mathrm{Im}(\varphi)=M\cap T_p$, whence the statement will follow immediately.

First, take $\alpha(n)\in I(\mathcal{D}_1^*)$ and let us prove that $(n,[kn]_p)\in M\cap T_p$. Call $u=2m-n$, $v=2o-n$ and $w=n$. Then $\alpha(n)=\beta(u,v,w)$ and $(u,v,w)$ is a centered-trace one triple. In particular, $u+v+w=p$ and $u,v,w$ are all odd. Moreover, $u=[kn]_p$. Thus, we have that $n$ and $[kn]_p$ are odd and non-negative (in fact positive), and that $n+[kn]_p=p-v<p$, so $(n,[kn]_p)\in M\cap T_p$.

Conversely, let $(x,y)\in M\cap T_p$ and let us prove that $(x,y)\in\mathrm{Im}(\varphi)$. Because $(x,y)\in T_p$ we have that $x+y\leq p$. If $x+y=p$, then $x$ and $y$ are of different parity, but this cannot happen due to the hypothesis that $(x,y)\in M$. Hence, $x+y<p$, so $0\leq x,y<p$. On the other hand, we have that $(x,y)\in \Lambda$, so $y\equiv kx\,(\mathrm{mod}\,p)$. Necessarily, $y=[kx]_p$. Define $z=p-x-y.$ Since $x$ and $y$ are positive and odd and $x+y<p$, we have $0<z<p$, and $z$ is odd as well. Moreover, $$z\equiv-x-y\equiv-(1+k)x\equiv k^2x\,(\mathrm{mod}\,p).$$ Since $k^{\circ}\equiv k\,(\mathrm{mod}\,p)$ and $x,y,z,k^{\circ}$ are odd, we have that $y\equiv k^{\circ}x\,(\mathrm{mod}\,2p)$ and $z\equiv(k^{\circ})^2x\,(\mathrm{mod}\,2p)$. Hence, $y=[k^{\circ}x]_{2p}$ and $z=[(k^{\circ})^2x]_{2p}$. Together with $x+y+z=p$, this shows that $(y,z,x)$ is a centered trace-one triple. Since $0<x,y,z<p$, $\beta(y,z,x)\in\mathcal{D}_1^*$, so its integrality follows from Proposition \ref{pro:centertripposit}. Moreover, using the description at Corollary \ref{coro:cand1stparall}, $\beta(y,z,x)=\alpha(x)$. By Corollary \ref{coro:charactcenttrace1}, $\beta(y,z,x)=\alpha(x)\in I(\mathcal{D}_1^*)$, and $\varphi(\alpha(x))=(x,[kx]_p)=(x,y)$.
\end{proof}

Let $\{b_1,b_2\}$ be a Gauss-reduced basis of the lattice $L$. This means that $b_1$ is the vector of $L$ with the shortest norm $||b_1||=\lambda_1(L)$, and $b_2$ is the one that realizes the second successive minimal norm. In addition, consider the centered fundamental parallelogram of $L$: $$P=\Big\{sb_1+tb_2\,\mid\,s,t\in\Big[-\frac{1}{2},\frac{1}{2}\Big]\Big\}.$$ It has area $$\mathrm{area}(P)=\mathrm{det}(L)=4p.$$

\begin{lem}\label{lem:normb2bound} The norm of $b_2$ is upper bounded as $$||b_2||\leq2\sqrt{2p}.$$
\end{lem}
\begin{proof}
Since $\{b_1,b_2\}$ is a basis of $L$, $\mathrm{area}(P)=||b_1||\,||b_2||\,|\mathrm{sin}(\angle(b_1,b_2)|$. By definition of Gauss-reduced basis, $||b_1||\leq||b_2||$ and $|\mathrm{sin}(\angle(b_1,b_2))|\geq\frac{\sqrt{3}}{2}$. In addition, $||b_1||\geq2\sqrt{\frac{2p}{3}}$. We deduce that $$\mathrm{area}(P)\geq2\sqrt{\frac{2p}{3}}||b_2||\frac{\sqrt{3}}{2}=\sqrt{2p}||b_2||.$$ Since $\mathrm{area}(P)=4p$, we deduce that $$||b_2||\leq\frac{4p}{\sqrt{2p}}=2\sqrt{2p}.$$
\end{proof}

Call $d\coloneqq\frac{||b_1||+||b_2||}{2}$, which is the average between $||b_1||$ and $||b_2||$. Given $u=sb_1+tb_2\in P$, $$||u||\leq|s|\,||b_1||+|t|\,||b_2||\leq\frac{||b_1||+||b_2||}{2}=d.$$ Hence $P\subset \overline{B_d}(0)$, the closed ball centered at $0$ with radius $d$. Now, define \begin{equation*}
    \begin{split}
        T_p^{(-d)}&\coloneqq\{z\in T_p\,\mid\,z+B_d(0)\subset T_p\}
        \\&=\{z\in T_p\,\mid\,\mathrm{dist}(z,\mathbb{R}^2-T_p)\geq d\}.
    \end{split}
\end{equation*} The points of $T_p^{(-d)}$ lie in the closed region of the plane determined by the lines $\{x=0\}$, $\{y=0\}$ and $\{x+y=p\}$. A point $(x,y)\in T_p$ has distances $x$ and $y$ with respect to the first two respectively, while its distance with the latter is $\frac{p-x-y}{\sqrt{2}}$. This is lower bounded by $d$ if and only if $x+y\leq p-\sqrt{2}d$. Then, $$T_p^{(-d)}=\{(x,y)\in T_p\,\mid\,x\geq d,\,y\geq d,\,x+y\leq p-\sqrt{2}d\}.$$ Note that if $d>\frac{p}{2+\sqrt{2}}$, then $T_p^{(-d)}=\emptyset$. On the other hand, let $U=\underset{m\in T_p\cap M}{\bigcup}(m+P)$.

\begin{lem}\label{lem:inclureg} The following chain of inclusions holds: $$T_p^{(-d)}\subset U\subset T_p+\overline{B_d}(0).$$
\end{lem}
\begin{proof}
Let $z\in T_p^{(-d)}$. Note that we can write $M=m_0+L$ for some $m_0\in M$. Since $P$ is a fundamental parallelogram for $L$, the cells $m+P$ with $m\in M$ cover the whole plane. Therefore, there are $m\in M$ and $u\in P$ such that $z=m+u$. Now, because $u\in P\subset\overline{B_d}(0)$, we have $$||z-m||=||u||\leq d,$$ and $z+\overline{B_d}(0)\subset T_p$ by definition of $T_p^{(-d)}$. Hence $m\in T_p$, proving that $z\in m+P$ with $m\in T_p\cap M$. Hence $z\in U$.

Let $z\in U$. Then there are $m\in T_p\cap M$ and $u\in P$ such that $z=m+u$. Again, $u\in P\subset\overline{B_d}(0)$, so $z\in T_p+\overline{B_d}(0)$.
\end{proof}

Let us find the areas of the regions involved in the previous inequalities.

We start with $T_p^{(-d)}$. We know that it has area $0$ when $d\geq\frac{p}{2+\sqrt{2}}$, so we assume otherwise. First, we determine its vertexes. For points $(x,y)\in T_p^{(-d)}$ we have $x\geq d$, $y\geq d$ and $x+y\leq p-\sqrt{2}d$, so $T_p^{(-d)}$ is the triangle with vertexes $(d,d)$, $(x_0,d)$ and $(d,x_0)$, where $x_0$ is the number determined by the condition that $x_0+d=p-\sqrt{2}d$; namely, $x_0=p-(1+\sqrt{2})d$. We see that the two equal sides have length $p-(2+\sqrt{2})d$, whence $$\mathrm{area}(T_p^{(-d)})=\frac{(p-(2+\sqrt{2})d)^2}{2}.$$ The formula $$\mathrm{area}(T_p^{(-d)})=\frac{1}{2}\mathrm{max}\{p-(2+\sqrt{2})d,0\}^2$$ gives the area of $T_p^{(-d)}$ for both cases.

As for $U$, we have that all cells $m+P$ with $m\in M\cap T_p$ have pairwise disjoint interiors, and each of them have $$\mathrm{area}(m+P)=\mathrm{area}(P)=4p.$$ By Proposition \ref{pro:I(p)geom}, $$\mathrm{area}(U)=4pI(p).$$

Finally, for $T_p+B_d$ we use the Steiner's outer parallel-body formula (see \cite[Chapter 4, \textsection 4.1]{schneider2013}): $$\mathrm{area}(T_p+B_d)=\mathrm{area}(T_p)+\mathrm{perimeter}(T_p)d+\pi d^2.$$ It is trivial that $\mathrm{area}(T_p)=\frac{p^2}{2}$ and $\mathrm{perimeter}(T_p)=(2+\sqrt{2})p$. Then, $$\mathrm{area}(T_p+B_d)=\frac{p^2}{2}+(2+\sqrt{2})pd+\pi d^2.$$

\begin{thm} The number $I(p)$ of indecomposables of $K$ at $\mathcal{D}_1^*$ satisfies $$\Big|I(p)-\frac{p}{8}\Big|\leq(1+\sqrt{2})\sqrt{p}+2\pi.$$
\end{thm}
\begin{proof}
Taking areas at the chain of inclusions from Lemma \ref{lem:inclureg}, we have $$\frac{1}{2}\mathrm{max}\{p-(2+\sqrt{2})d,0\}^2\leq 4pI(p)\leq\frac{p^2}{2}+(2+\sqrt{2})pd+\pi d^2.$$ Note that $$\frac{1}{2}\mathrm{max}\{p-(2+\sqrt{2})d,0\}^2\geq\frac{p^2}{2}-(2+\sqrt{2})pd.$$ Thus, we get $$\frac{p^2}{2}-(2+\sqrt{2})pd\leq 4pI(p)\leq\frac{p^2}{2}+(2+\sqrt{2})pd+\pi d^2.$$ Equivalently, $$-(2+\sqrt{2})pd\leq 4pI(p)-\frac{p^2}{2}\leq(2+\sqrt{2})pd+\pi d^2.$$ We deduce that $$\Big|4pI(p)-\frac{p^2}{2}\Big|\leq(2+\sqrt{2})pd+\pi d^2.$$ Now, dividing by $4p$, we obtain $$\Big|I(p)-\frac{p}{8}\Big|\leq\frac{(2+\sqrt{2})pd+\pi d^2}{4p}.$$ Finally, from Lemma \ref{lem:normb2bound}, we have that $d\leq ||b_2||\leq2\sqrt{2p}$, so \begin{equation*}
    \begin{split}
        \Big|I(p)-\frac{p}{8}\Big|&\leq\frac{(2+\sqrt{2})p2\sqrt{2p}+8\pi p}{4p}
        \\&=(1+\sqrt{2})\sqrt{p}+2\pi.
    \end{split}
\end{equation*}
\end{proof}

\section{Indecomposables in the second parallelepiped}

In this part, we look at the second parallelepiped $\mathcal{D}_2$, whose edges are the units $1$, $\rho^2$ and $(\rho')^{-2}$. This parallelepiped contains the triangle of indecomposables $\blacktriangle$ from $\Z[\rho]$. First, we show that almost all of the elements of $\blacktriangle$ decompose in $\O_K$. Furthermore, in Subsection \ref{subsect:new_inde_second}, we provide some indecomposables that do not originate from $\Z[\rho]$. In this section, we assume $p\geq 7$. 

\subsection{Indecomposables from $\blacktriangle$}\label{sec:indectriangle}

In this part, we want to prove that only some of the elements from $$\blacktriangle=\{-v-w\rho+(v+1)\rho^2\,|\,0\leq v\leq a,\,v(a+2)+1\leq w\leq (v+1)(a+1)\}$$ remain indecomposable in $\O_K$, which is the statement of Theorem \ref{thm:indectriangle}. Namely:

\begin{thm}\label{thm:main}
Let
\begin{equation*}
 L=\frac{a+3+3k}{p}-2.
\end{equation*}
Then indecomposables in $\blacktriangle$ are the following:
\begin{align*}
 &-w\rho+\rho^2,
 &&1\le w\le L;\\
 &-v-\bigl(v(a+2)+1\bigr)\rho+(v+1)\rho^2,
 &&a-L+1\le v\le a;\\
 &-v-(v+1)(a+1)\rho+(v+1)\rho^2,
 &&0\le v\le L-1.
\end{align*}
Therefore, we obtain $3L$ elements.
\end{thm}

For that, we will need to prove several auxiliary results. We will start with the study of the bound $L$.

\begin{lem}\label{lem:parameters}
The bound $L$ is an integer and, moreover, $1\leq L<a$.
\end{lem}

\begin{proof}
From Proposition \ref{pro:propskl} \ref{pro:propskl4}, we know that 
\[
a\equiv -k-l-1\equiv -3k-3\;(\text{mod }p).
\]
That implies that $L=\frac{a+3+3k}{p}-2$ is an integer. Then, 
\[
L=\frac{a+3+3k}{p}-2<a
\]
is equivalent to
\[
0<(p-1)a+2p-3k-3,
\]
which is clearly true since $2p>2k$ and 
\[
(p-1)a\geq ka\geq 41k\geq k+3
\]
for $k\geq 1$. To see the lower bound, we know that in our cases, $p^2\neq \Delta$. Therefore, $\frac{\Delta}{p^2}\neq 1$, and this is a product of primes congruent to $1$ modulo $3$ and, possibly, $9$. The smallest such prime is $7$, giving that $\Delta\geq 7p^2$, which is also true if $9|\Delta$. If $a\leq 2p$, we get
\[
\Delta\leq 4p^2+6p+9<7p^2
\]
for $p\geq 7$, which is a contradiction. Therefore $2p<a$, implying
\[
L=\frac{a+3+3k}{p}-2=\frac{a-2p+3+3k}{p}>0.
\]
\end{proof}

In \cite{kalatinkova}, we used the element
\[
\delta=\frac{1}{\Delta}(-4-a+(-1-2a)\rho+2\rho^2)(-(a+2)-a\rho+\rho^2).
\]
from $\Z[\rho]^{\vee,+}$ to prove that some elements from $\blacktriangle$ are indecomposables of $\Z[\rho]$. A direct computation shows that
\[
\text{Tr}(\delta(c_0+c_1\rho+c_2\rho^2))=c_0+c_2,
\]
and this is true even if $c_0$, $c_1$ and $c_2$ are not integers. Moreover, if $c_0+c_1\rho+c_2\rho^2$ is totally positive, then $c_0+c_2$ is necessarily positive.

As in the case of $\mathcal{D}_1$, in order to simplify the study of $\mathcal{D}_2$ we consider a transformation $$\begin{array}{rccl}
    S\coloneqq & K & \longrightarrow & K, \\
     & \alpha & \longmapsto & \alpha'(\rho')^{-2}.
\end{array}$$ Since $\rho\rho'\rho''=1$, we have $$S^2(\alpha)=S(\alpha'(\rho')^{-2})=\alpha''(\rho'\rho'')^{-2}=\alpha''\rho^2.$$ Moreover, it is straightforward to check that $S^3=\mathrm{Id}$; equivalently, $S$ and $S^2$ are mutually inverse. In fact, with the notation at \cite[Section 5.1]{kalatinkova} and \cite[Section 5.5.2]{giltinkova2025}, these are the transformations $T_1$ and $T_2$ respectively.

Now, let us suppose that $X,Y,Z\in\Z$ are such that $X+Y+Z=at$ for some $t\in\N$. Let us define the elements
\begin{equation}\label{eq:A}
 A(t;X,Y,Z)=-X-\bigl((a+2)X+t+Y\bigr)\rho+(X+t)\rho^2.
\end{equation}
We see that $\text{Tr}(\delta A(t;X,Y,Z))=t$. If we return to elements in $\blacktriangle$ and put
\begin{equation}\label{eq:coordinates}
 x=v,\qquad y=w-v(a+2)-1,\qquad z=(v+1)(a+1)-w,
\end{equation}
then
\[
 \blacktriangle=\{A(1;x,y,z)\mid x,y,z\in\mathbb Z_{\ge0},\ x+y+z=a\}.
\]
\begin{lem}\label{lem:transfperm} Fix $t\in\N$ and let $X,Y,Z\in\Z$ be such that $X+Y+Z=at$. Then
\[
S(A(t;X,Y,Z))=A(t;Y,Z,X).
\]
\end{lem}
\begin{proof}
Let us reorganize the expression \eqref{eq:A} so as to write
\[
A(t;X,Y,Z)=X(\rho^2-(a+2)\rho-1)-Y\rho+t(\rho^2-\rho).
\]
Now, we calculate
\[
S(\rho)=\frac{1}{\rho'}=-\frac{\rho}{\rho+1}=1+(a+1)\rho-\rho^2.
\]
While the first equality comes from $\rho'=-1-\frac{1}{\rho}$, the second one is obtained by using that $f$ is the minimal polynomial of $\rho$. Similarly,
\[
S(\rho^2-\rho)=(\rho')^{-2}((\rho')^2-\rho')=1-\frac{1}{\rho'}=-(a+1)\rho+\rho^2,
\]
\begin{equation*}
    \begin{split}
        S(\rho^2-(a+2)\rho-1)&=1-\frac{a+2}{\rho'}-\frac{1}{(\rho')^2}
        \\&=1+(a+2)\frac{\rho}{\rho+1}-\frac{\rho^2}{(\rho+1)^2}
        \\&=\rho.
    \end{split}
\end{equation*} The last equality is due to the identity 
\[
\rho(\rho+1)^2=1+(a+4)\rho+(a+2)\rho^2,
\] 
which comes directly from $f(\rho)=0$. By linearity, we get 
\begin{equation*}
    \begin{split}
        S(A(t;X,Y,Z))&=X\rho-Y(1+(a+1)\rho-\rho^2)+t(-(a+1)\rho+\rho^2)
        \\&=-Y-((a+1)(Y+t)-X)\rho+(Y+t)\rho^2.
    \end{split}
\end{equation*} Since $X+Y+Z=at$, 
\[
(a+1)(Y+t)-X=(a+1)Y+(a+1)t+Y+Z-at=(a+2)Y+t+Z.
\]
Hence, 
\[
S(A(t;X,Y,Z))=-Y-((a+2)Y+t+Z)\rho+(Y+t)\rho^2=A(t;Y,Z,X).
\]
\end{proof}

Now, we want to look at these elements when they are divided by $p$.

\begin{lem}\label{lem:coordinates}
An element $\frac{1}{p}A(t;X,Y,Z)$ with $X+Y+Z=at$ belongs to $\O_K$ if and only if 
\begin{equation}\label{eq:congrcond}
    X\equiv Y\equiv Z\equiv k^2t\;(\textup{mod } p).
\end{equation}
\end{lem}

\begin{proof}
We know that there are $s_1,s_2,s_3\in\Q$ such that 
\[
\frac{1}{p}A(t;X,Y,Z)=s_1+s_2\rho+s_3\frac{k+l\rho+\rho^2}{p}.
\]
This element belongs to $\O_K$ if and only if $s_1,s_2,s_3\in\Z$.
On the other hand, we see that $s_3=X+t$. Then, 
\[
s_1=\frac{-X-k(X+t)}{p},
\]
which is an integer if and only if
\[
-X-k(X+t)\equiv 0\;(\text{mod }p).
\]
This is equivalent to
\[
-kt\equiv (k+1)X\equiv -k^2X\;(\text{mod }p).
\]
If we multiply it by $-k$ and use $k^3\equiv 1\;(\text{mod }p)$, we obtain
\[
X\equiv k^2t\;(\text{mod }p).
\]
For $Y$, we see that
\[
s_2=\frac{-(a+2)X-t-Y-l(X+t)}{p}.
\] 
We saw in the proof of Lemma \ref{lem:parameters} that $a\equiv-3k-3\,(\mathrm{mod}\,p)$. By Proposition \ref{pro:propskl} \ref{pro:propskl1}, $a\equiv3k^2\,(\mathrm{mod}\,p)$. Then, $s_2\in\mathbb{Z}$ if and only if
\begin{align*}
Y&\equiv -(a+2)X-t-l(X+t)\\
&\equiv -(3k^2+2)k^2t-t-(2k+2)(k^2t+t)\\
&\equiv -3kt-2k^2t-t+2k(k+1)t\\
&\equiv -3(k+1)t-2k^2t\\
&\equiv 3k^2t-2k^2t\equiv k^2t\;(\text{mod }p).
\end{align*}
Finally, we have
\[
Z=at-X-Y\equiv 3k^2t-k^2t-k^2t\equiv k^2t\;(\text{mod }p).
\]
That gives our assertion. 
\end{proof}

Next, we will study under which conditions these elements are totally positive.

\begin{lem}\label{lem:positivity}
Let $1\le t\le p-1$, and let $X,Y,Z\in\Z$ satisfy $X+Y+Z=at$ and $X\equiv Y\equiv Z\equiv k^2t\,(\mathrm{mod}\,p)$. Let $d\in\Z$ and call $L_d=1+\frac{(a+3)d-3t}{p}$. The following statements are equivalent:
\begin{enumerate}[label=\arabic*)]
    \item\label{lem:positivity1} $A(t;X,Y,Z)\succ0$.
    \item\label{lem:positivity2} $X,Y,Z\geq-t$, at most one of $X,Y,Z$ is negative, and if exactly one is negative, say $X=-d$ with $d>0$, then $1\leq d<t$, $t=[-kd]_p$ and $Y\geq pL_d-d$.
\end{enumerate}
\end{lem}
\begin{rmk}\normalfont In the statement \ref{lem:positivity2}, Lemma \ref{lem:transfperm} ensures cyclic symmetry between $X$, $Y$ and $Z$. More accurately, if exactly one of $X$, $Y$ and $Z$ is negative, there is no loss of generality in assuming that $X$ (or $Y$, or $Z$) is negative. Moreover, if $Y$ (resp. $Z$) is negative, then $Z\geq pL_d-d$ (resp. $X\geq pL_d-d$).
\end{rmk}

\begin{proof}
First, we assume that $A(t;X,Y,Z)\succ0$. 
Using $\rho'=-1-\frac{1}{\rho}$ leads to
\begin{equation*}
 \frac{A(t;X,Y,Z)'}{-\rho'}
 =E_t(X,Y):=Y+(a+2)X+2t+
 \left(\frac1\rho+\frac1{\rho+1}\right)X+\frac t\rho.
\end{equation*}
By Lemma \ref{lem:transfperm}, $A(t;Y,Z,X)$ and $A(t;Z,X,Y)$ are also totally positive. Then, we see that the condition $A(t;X,Y,Z)\succ0$ is equivalent to that all of $E_t(X,Y)$, $E_t(Y,Z)$ and $E_t(Z,X)$ are positive. If two of $X$, $Y$ and $Z$ were negative, let us say $X,Y\leq -1$, we would get   
\[
 E_t(X,Y)\leq-1-(a+2)+2t+\frac t\rho<2t-a-2<0
\]
since $2p<a$. Therefore, this is a contradiction. Then at most one of them is negative. Suppose that exactly one is negative, say $X=-d$ with $d>0$. Then $Y,Z\geq1$. From $X+Y+Z=at$ we get $Y=at+d-Z\leq at+d-1$. We claim that $d\leq t$. Assume otherwise that $d>t$. Then \begin{equation*}
    \begin{split}
        0<E_t(-d,Y)&=Y-(a+2)d+2t-\Big(\frac{1}{\rho}+\frac{1}{\rho+1}\Big)d+\frac{t}{\rho}
        \\&\leq at-(a+1)d+2t-1+\frac{t}{\rho}
        \\&\leq at-(a+1)(t+1)+2t-1+\frac{t}{\rho}
        \\&=t-a-2+\frac{t}{\rho},
    \end{split}
\end{equation*} which is negative because $a>p$. Thus, we obtain a contradiction. We have proved that $X\geq-t$. Applying $S$ successively to get $A(t;Y,Z,X)$ and $A(t;Z,X,Y)$, we obtain the same about $Y$ and $Z$.

Moreover, since $X\equiv Y\equiv Z\equiv k^2t\pmod p$, none of these three coordinates is equal to zero. 

If $X=-d<0$, the bound $X\geq -t$ gives $d\leq t$. Furthermore,
\[
X=-d\equiv k^2t\;(\text{mod }p).
\]
Therefore, if we multiply this equation by $k$, we get
\[
t\equiv -kd\;(\text{mod }p).
\]
Moreover, we can exclude $d=t$ since otherwise, $k\equiv -1\;(\text{mod }p)$, which is not true. 

The inequality $E_t(-d,Y)>0$ gives
\begin{equation*}
 Y>(a+2)d-2t+\theta\qquad \text{ for }\qquad
 \theta=\frac{d-t}{\rho}+\frac d{\rho+1}\in(-1,1).
\end{equation*}
The number $Y_0=pL_d-d$ is congruent $-d$ modulo $p$, and
\[
 Y_0-((a+2)d-2t)=p-t,
\]
implying
\[ 
 Y_0-p-((a+2)d-2t)=-t.
\]
Hence, we see that among all positive integers $Y$ congruent to $-d$, $Y_0$ is the smallest, so necessarily $Y\geq Y_0$.  

Conversely, suppose that we are under the hypotheses of \ref{lem:positivity2}. Due to Lemma \ref{lem:transfperm}, in order to prove that $A(t;X,Y,Z)$ is totally positive, it is enough to check that $E_t(X,Y),E_t(Y,Z),E_t(Z,X)>0$. If $X$, $Y$ and $Z$ are all positive, then it is trivial. Otherwise, suppose that $X=-d$ with $d>0$. By hypothesis we have that $1\leq d<t$, $t=[-kd]_p$ and $Y\geq Y_0$. The equality $Y_0=p-t+(a+2)d-2t$ that we saw in the previous implication also holds in this one, giving $Y\geq p-t+(a+2)d-2t$. Then $$E_t(-d,Y)=Y-(a+2)d+2t-\theta\geq p-t-\theta>0$$ because $t<p$ and $\theta\in(-1,1)$. Since $Y,Z>0$, it is immediate that $E_t(X,Y)>0$ as well. Finally, $$E_t(Z,-d)=-d+(a+2)Z+2t+\Big(\frac{1}{\rho}+\frac{1}{\rho+1}\Big)Z+\frac{t}{\rho}>2t-d>0.$$ This concludes the proof.
\end{proof}

From different values of $d$, we obtain bounds $L_d$. Now, we will show that they can all be lower-bounded by $L$.  

\begin{lem}\label{lem:minimum}
For every $d$ satisfying $1\leq d<t$ and $t=[-kd]_p$, we have $L_d\ge L$. Equality is attained at $d=1$, with $t=t_0\coloneqq p-k$.
\end{lem}

\begin{proof}
For $d=1$, the relation $t=[-kd]_p=[-k]_p$ implies $t_0=p-k>1$ and 
\[
L_1=1+\frac{(a+3)\cdot 1-3t}{p}=1+\frac{a+3-3(p-k)}{p}=\frac{a+3+3k}{p}-2=L.
\]
For general $d$, we have $t=[dt_0]_p\leq dt_0$, so
\[
 L_d-L=\frac{(a+3)(d-1)-3(t-t_0)}p
 \ge(d-1)\frac{a+3-3t_0}{p}=(d-1)(L-1)\ge0
\]
by Lemma~\ref{lem:parameters}.
\end{proof}

Since $p\O_K\subseteq\Z[\rho]$, for each $\alpha\in\O_K^+$ there are unique integers $t,X,Y,Z\in\Z$ with $X+Y+Z=at$ such that $$\alpha=\frac{1}{p}A(t;X,Y,Z).$$ Indeed, writing $p\alpha=c_0+c_1\rho+c_2\rho^2$ for $c_0,c_1,c_2\in\Z$, necessarily $t=c_0+c_2$, $X=-c_0$, $Y=-c_1-(a+2)X-t$ and $Z=at-X-Y$. Moreover, $$\mathrm{Tr}(\delta\alpha)=\frac{t}{p}>0.$$ Consequently, the only candidate for a decomposition of an element $A(1;X,Y,Z)\in\blacktriangle$ is of the form\[
A(1;x,y,z)=\frac{1}{p}A(t_1;X_1,Y_1,Z_1)+\frac{1}{p}A(t_2;X_2,Y_2,Z_2)
\]
where $\frac{t_1}{p}+\frac{t_2}{p}=1$, $1\leq t_1,t_2\leq p-1$, $X_1+Y_1+Z_1=at_1$ and $X_2+Y_2+Z_2=at_2$, and both of these elements satisfy conditions related to integrality and total positivity from Lemmas \ref{lem:coordinates} and \ref{lem:positivity}.
 
First, we look at the elements in $\blacktriangle$ that do not lie on the borders and show that they are decomposable.

\begin{lem}\label{lem:interior}
If $x,y,z\ge1$ and $x+y+z=a$, then $A(1;x,y,z)$ is decomposable in $\mathcal O_K$.
\end{lem}

\begin{proof}
Set $r=[2k^2]_p$ and $N=(2a-3r)/p$. The integer $N$ is nonnegative, since, clearly, $2a>4p>3r$. The fact that it is an integer follows from $a\equiv 3k^2\;(\text{mod }p)$. Moreover, we have $N\leq a-3$ because of 
\[
-3r\leq (p-2)a-3p,
\]
which is true for $a>2p$ and $p\geq 7$.
Let us choose integers $b_1,b_2$ and $b_3$ such that
\[
 0\le b_1\le x-1,\quad0\le b_2\le y-1,\quad0\le b_3\le z-1,
 \qquad b_1+b_2+b_3=N.
\]
Note that such $b_1$, $b_2$ and $b_3$ exist since $x+y+z=a$ and $N\leq a-3$.  
Then we can put
\[
 (X_1,Y_1,Z_1)=(r+pb_1,r+pb_2,r+pb_3).
\]
We see that
\[
X_1+Y_1+Z_1=3r+p(b_1+b_2+b_3)=3r+pN=2a,
\]
giving $t_1=2$. Moreover, we have
\[
r+pb_i\equiv r\equiv 2k^2\;(\text{mod }p);
\]
thus $\frac{1}{p}A(t_1;X_1,Y_1,Z_1)\in\O_K$ by Lemma \ref{lem:coordinates}.
Since all the coordinates are positive, we know that $A(t_1;X_1,Y_1,Z_1)$ is totally positive by Lemma \ref{lem:positivity}.

To verify that this decomposition is valid, we also need to look at 
\[
\frac{1}{p}A(t_2;X_2,Y_2,Z_2)=\frac{1}{p}A(p-2,px-X_1,py-Y_1,pz-Z_1).
\]
The integrality follows immediately from the integrality of the other two elements. Furthermore,
\[
X_2=px-X_1=p(x-b_1)-r>0
\]
since $p>r$ and $x-b_1\geq 1$, and the same conclusion can be drawn for the other two coefficients. Therefore, $A(t_2;X_2,Y_2,Z_2)$ is totally positive by Lemma \ref{lem:positivity}. With this, we complete the proof, as we indeed found a suitable decomposition of $A(1;x,y,z)$. 
\end{proof}

As suggested by the statement of our theorem, the situation is different at the borders of the triangle, which is discussed in the following proposition.  

\begin{pro}\label{pro:boundary}
Let $y,z\in\mathbb Z_{\geq 0}$ where $y+z=a$. Then $A(1;0,y,z)$ is decomposable in $\O_K$ if and only if $y\geq L$ and $z\geq 1$.  
\end{pro}

\begin{proof}
The proof consists of two parts. First, we prove that the elements not satisfying the above conditions are indecomposable even in $\O_K$. Then, we find a decomposition for the remaining elements.

Again, consider the decomposition of the form
\[
A(1;0,y,z)=\frac{1}{p}A(t_1;X_1,Y_1,Z_1)+\frac{1}{p}A(t_2;X_2,Y_2,Z_2),
\]
and let us take $X_1=-d$ where $1\leq d<t_1$, giving $X_2=d$. To satisfy the conditions of Lemma \ref{lem:coordinates}, $Y_2$ and $Z_2$ need to be both congruent to $d$ modulo $p$. Moreover, by Lemma \ref{lem:positivity} \ref{lem:positivity2}, they are lower bounded by $-t_2$. If one of them was negative, we would get
\[
p-d<t_2=p-t_1,
\]
giving $t_1<d$, which is a contradiction with our choice of $d$. Therefore, all of $X_2$, $Y_2$ and $Z_2$ are positive and, moreover, lower bounded by $d$.  

Then, by Lemma \ref{lem:positivity}, we have $Y_1\geq pL_d-d$ and $Z_1>0$. Since $Z_1\equiv-d\pmod p$ by Lemma \ref{lem:coordinates}, we also get $Z_1\geq p-d$. Then
\[
py=Y_1+Y_2\geq pL_d-d+d=pL_d
\]
and
\[
pz=Z_1+Z_2\geq p-d+d=p.
\]
That gives $y\geq L_d\geq L$ by Lemma \ref{lem:minimum}.
Since $d\geq 1$, it is clear that such a decomposition is impossible if $z=0$ or $y<L$, giving the indecomposibility in these cases.  

Conversely, suppose $y\geq L$ and $z\geq 1$. Put
\[
 t_0=p-k \qquad \text{ and } \qquad H=\frac{at_0+3}{p}.
\]
Then $H\in\Z$, which follows from $a\equiv 3k^2\;(\text{mod }p)$, and, moreover, $H\le a$, because $ak\ge3$. Furthermore, we see that
\[
 H-L-1=\frac{at_0+3}{p}-\frac{a+3+3k}{p}+2-1=\frac{a(t_0-1)+3t_0}{p}-2>0,
\]
since $t_0=p-k\ge2$ and $a>2p$. Let us define
\[
 b=\max\{L,H-z\}\qquad\text{ and }\qquad c=H-b.
\]
The inequalities $L+1\leq H\leq a= y+z$, $y\geq L$ and $z\geq 1$ imply
\[
 L\le b\leq y,\qquad\text{ and }\qquad 1\le c\le z.
\]
Now, let us put 
\begin{align*}
 A(1;0,y,z)&=\frac1p A(t_0;-1,pb-1,pc-1)\notag\\
 &+\frac1p A(p-t_0;1,p(y-b)+1,p(z-c)+1).
\end{align*}
We see that
\[
X_1+Y_1+Z_1=-1+pb-1+pc-1=pb+pc-3=pH-3=at_0+3-3=at_0.
\]
Moreover, 
$X_1=-1\equiv -k^3\equiv k^2t_0\;(\text{mod }p)$, and, from this also
$$Y_1\equiv Z_1\equiv -1\equiv k^2t_0\;(\text{mod }p).$$ Therefore, $\frac{1}{p}A(t_0;X_1,Y_1,Z_1)$ is integral by Lemma \ref{lem:coordinates}, and the same is true for $\frac{1}{p}A(p-t_0;X_2,Y_2,Z_2)$. Then, using Lemma \ref{lem:positivity}, $A(t_0;-1,pb-1,pc-1)$ is totally positive since 
\[
pb-1\geq pL-1=pL_1-1
\]
and $pc-1>0$. The element $A(p-t_0;1,p(y-b)+1,p(z-c)+1)$ is also totally positive since all its coordinates are positive. This proves the decomposability in this case.      
\end{proof}

Now, we have everything we need to prove Theorem~\ref{thm:main}. 

\begin{proof}[Proof of Theorem~\ref{thm:main}]
First, Lemma~\ref{lem:interior} shows that every element not lying on the border is decomposable. Then, Proposition~\ref{pro:boundary} shows that on the boundary with $x=0$, the indecomposable integers are elements
$A(1;0,y,z)$ with $0\leq y<L$ and $z\geq 1$. Using the transformations $S$ and $S^2$, we get exactly three lines on the border of $\blacktriangle$.
\end{proof}

\subsection{Further indecomposables} \label{subsect:new_inde_second}

Moreover, we were also able to identify some indecomposables lying at the second parallelepiped that do not belong to $\blacktriangle$.

\begin{pro}\label{pro:furterindec}
The elements $-zg_2+g_3$ are indecomposable for $1\leq z\leq \frac{a-(p-k-l-1)}{p}$. The same is thus true for $S(-zg_2+g_3)$ and $S^2(-zg_2+g_3)$. 
\end{pro}

\begin{proof}
First, we know that $\frac{a-(p-k-l-1)}{p}$ is an integer by Proposition \ref{pro:propskl} \ref{pro:propskl4}. 
Then, we immediately see that $\text{Tr}((-zg_2+g_3)(\varphi_1+\varphi_3))=1$, where $\varphi_1+\varphi_3$ is a totally positive element of the codifferent (see \cite[Proof of Proposition 4.3]{giltinkova2024}). Therefore, it is enough to show that the elements $-zg_2+g_3$ are totally positive. We have
\[
-zg_2+g_3=\frac{k(a^2+3a+3)+(a+1)(pz-l)}{p(a^2+3a+3)}+\frac{a^2+3a+3+(a+2)(l-pz)}{p(a^2+3a+3)}\rho^2+\frac{pz-l}{p(a^2+3a+3)}(\rho')^{-2}.
\]
Regarding the first coefficient, we see that
\[
k(a^2+3a+3)+(a+1)(pz-l)\geq k(a^2+3a+3)+(a+1)(p-l)> 0.
\]
For the second coefficient, we obtain
\[
a^2+3a+3+(a+2)(l-pz)\geq a^2+3a+3+(a+2)(l-(a-(p-k-l-1)))=(a+2)(p-k)+1>0. 
\]
The coefficient before $(\rho')^{-2}$ is clearly positive since $z\geq 1$ and $p>l$. Thus, the elements $-zg_2+g_3$ lie inside the second parallelepiped and, therefore, are totally positive. 
\end{proof}

Moreover, it is not hard to prove that the above elements lie indeed inside the second parallelepiped.

\printbibliography[heading=bibintoc]

\end{document}